\pdfoutput=1
\documentclass[a4paper,12pt,english]{amsart}
\usepackage[a4paper]{geometry}
\usepackage[utf8]{inputenc}
\usepackage{cite}
\usepackage{url}
\usepackage{xcolor}
\usepackage{graphicx}
\usepackage{soul}
\usepackage[normalem]{ulem}
\usepackage{mathtools}  
\mathtoolsset{showonlyrefs}
\usepackage{hyperref}
\usepackage[foot]{amsaddr}
\usepackage{enumerate}

\usepackage{amssymb}
\allowdisplaybreaks[4]

\usepackage{bbm}

\newtheorem{theorem}{Theorem}[section]
\newtheorem{lemma}[theorem]{Lemma}
\newtheorem{assumption}[theorem]{Assumption}
\newtheorem{proposition}[theorem]{Proposition}
\newtheorem{corollary}[theorem]{Corollary}

\theoremstyle{definition}
\newtheorem{definition}[theorem]{Definition}
\newtheorem{remark}[theorem]{Remark}
\newtheorem{example}[theorem]{Example}

\numberwithin{equation}{section}
\newcommand{\Dcal} {{\mathcal D}}

\newcommand{\Fcal} {{\mathcal F}}
\newcommand{\Gcal} {{\mathcal G}}

\newcommand{\Tcal} {{\mathcal T}}

\newcommand{\Wcal} {{\mathcal W}}
\newcommand{\Xcal} {{\mathcal X}}

\newcommand{\Zcal} {{\mathcal Z}}

\newcommand{\Z}{\mathbb{Z}}
\newcommand{\R}{\mathbb{R}}
\newcommand{\N}{\mathbb{N}}
\newcommand{\Q}{\mathbb{Q}}
\renewcommand{\P}{\mathbb{P}}
\newcommand{\E}{\mathbb{E}}

\renewcommand{\epsilon}{\varepsilon}
\newcommand{\eps}{\varepsilon} % {\epsilon}

\newcommand{\<}{\langle}
\renewcommand{\>}{\rangle}

\usepackage{graphicx}
\usepackage{tikz}
\usepackage{atbegshi}

\AtBeginShipoutFirst{%
    \begin{tikzpicture}[remember picture, overlay]
        \node[anchor=north west, xshift=1in, yshift=-1.5cm] at (current page.north west) {%
            \includegraphics[width=2cm]{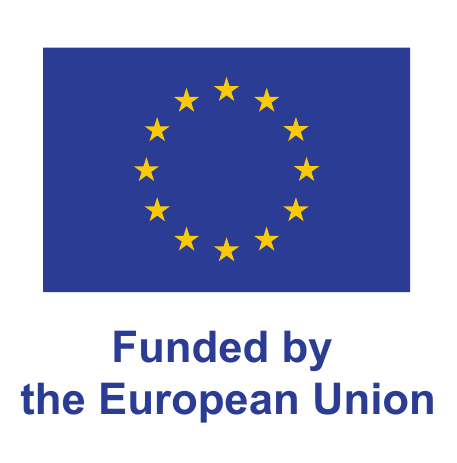} % Change filename, size or position as needed
        };
    \end{tikzpicture}%
}

\title[The stochastic porous medium Allen-Cahn equation]{The stochastic porous medium Allen-Cahn equation}

\author[J. M. T\"olle]{Jonas M. T\"olle}
\email{jonas.tolle@aalto.fi}

\address[JMT]{Aalto University\\
Department of Mathematics and Systems Analysis\\
PO Box 11100 (Otakaari 1, Espoo)\\
00076 Aalto\\
Finland}

\date{\today}

\begin{document}
\begin{abstract}
We study the stochastic porous medium equation with a reaction term of Allen-Cahn type and Wiener noise on a bounded domain with homogeneous Dirichlet boundary conditions. The reaction term is a continuous function of polynomial growth that satisfies a one-sided linear growth condition, for instance the difference of a linear function and a cubic. For every porous medium exponent greater than one and in every space dimension, we prove the existence of martingale solutions for sufficiently integrable initial data. If the reaction term is also locally Lipschitz continuous and satisfies conditions at zero and infinity, which depend on the porous medium exponent and the space dimension, we prove pathwise uniqueness, in a class of solutions with additional integrability, and the existence of a unique probabilistically strong solution. For the cubic Allen-Cahn nonlinearity and sufficiently integrable initial data, this covers every porous medium exponent up to five in every space dimension.
\end{abstract}
\maketitle

{\footnotesize\tableofcontents}

\section{Introduction}

In this paper, we study the stochastic porous medium equation with a reaction term of Allen-Cahn type,
\begin{equation}\label{eq:main}
du_t=\Delta(u^{[m]}_t)\,dt+F(u_t)\,dt+B(u_t)\,dW_t,\quad t>0,\quad u(0)=u_0,
\end{equation}
on a bounded domain $U\subset\R^d$ with Lipschitz boundary, subject to homogeneous Dirichlet boundary conditions. Here, $m>1$, $u^{[m]}:=|u|^{m-1}u$ and, more generally, $z^{[r]}:=|z|^{r-1}z$ for $r>0$ and $z\in\R$, with $0^{[r]}:=0$. Moreover, $W$ is a cylindrical Wiener process, $B$ is a noise coefficient, and $F\colon\R\to\R$ is a continuous function of polynomial growth such that $F(r)r\le\gamma r^2$ for every $r\in\R$ with some $\gamma\ge0$; see Subsection~\ref{subsec:setting} for the precise setting. Examples are the Allen-Cahn nonlinearity $F(u)=\gamma(u-u^3)$ and the Nagumo nonlinearity $F(u)=\gamma u(1-u)(u-\vartheta)$ with $\vartheta\in(0,1)$, see \cite{NAY:62}. We prove the existence of martingale solutions for every $m>1$ in every space dimension $d$. If $F$ is, in addition, locally Lipschitz continuous and satisfies conditions at zero and at infinity, which depend on $m$ and $d$, we also prove pathwise uniqueness, in a class of solutions with additional integrability, and the existence of a unique probabilistically strong solution; see Theorem~\ref{thm:main}. In every space dimension, this covers all $1<m\le5$ for the Allen-Cahn nonlinearity and all $1<m\le3$ for the Nagumo nonlinearity, if the initial datum is sufficiently integrable; see Example~\ref{ex:reaction} for these and further reaction terms.

\subsection{Physical motivation}\label{subsec:physics}

Porous medium equations arise from Darcy's law, see e.g.\ \cite{V:07}. Consider the density $\rho=\rho(t,x)\ge0$ of a substance that moves with velocity $v$ and is produced or removed with net growth rate $G$. Conservation of mass yields
\[\partial_t\rho+\operatorname{div}(\rho v)=\rho G.\]
Darcy's law states that the velocity is proportional to the negative pressure gradient, $v=-\frac{k}{\mu}\nabla P$, where $k>0$ is the permeability of the medium and $\mu>0$ is the viscosity. If the pressure is a power of the density, say $P=\frac{\mu}{k}\frac{m}{m-1}\rho^{m-1}$ with $m>1$, then $\rho v=-m\rho^{m-1}\nabla\rho=-\nabla(\rho^m)$, and we obtain
\[\partial_t\rho=\Delta(\rho^m)+\rho G.\]
For a polytropic gas in a porous medium, the pressure is proportional to $\rho^\alpha$ for some $\alpha\ge1$, and for $G=0$ we obtain the porous medium equation with $m=1+\alpha$. Since the diffusion coefficient $m\rho^{m-1}$ vanishes where $\rho=0$, disturbances propagate with finite speed, and the support of a solution is bounded by a free boundary, see \cite{V:07}.

The same structure appears in mechanical models of tissue and tumor growth \cite{PQV:14}. There, $\rho$ is the cell density, cells move away from regions of high pressure according to Darcy's law, and the growth rate $G$ is a decreasing function of the pressure that vanishes at the homeostatic pressure, at which cell division and cell death balance. Since the pressure is an increasing function of the density, a simple choice is $G=\gamma(1-\rho^2)$ with $\gamma>0$, for which the homeostatic density is $\rho=1$. This yields
\[\partial_t\rho=\Delta(\rho^m)+\gamma(\rho-\rho^3).\]
More generally, if the growth rate $G=G(\rho)$ is a function of the density that is bounded from above by $\gamma\ge0$, then the reaction term $F(\rho)=\rho G(\rho)$ satisfies $F(\rho)\rho\le\gamma\rho^2$, which is our main assumption on $F$. For instance, if $G$ is an affine decreasing function of the pressure, then $G=\gamma(1-c\rho^{m-1})$ with some $\gamma,c>0$, so that $F(\rho)=\gamma(\rho-c\rho^m)$. If the growth rate is negative at low densities, which is known as a strong Allee effect, then a typical reaction term is the Nagumo nonlinearity $\gamma\rho(1-\rho)(\rho-\vartheta)$ with a threshold density $\vartheta\in(0,1)$; for deterministic equations with degenerate diffusion and reaction terms of this type, see \cite{ACP:82,SGM:97}. For nonnegative solutions, the reaction term $\rho-\rho^3$ is of Fisher-KPP type, with the unstable equilibrium $0$ and the stable equilibrium $1$; for porous medium equations with reaction terms of this type, see \cite{SGM:94,HKLM:08,DQZ:20}. The homogeneous Dirichlet boundary condition for $\rho^m$ prescribes zero pressure on $\partial U$. If the growth rate is a fixed decreasing function of the pressure, then the limit $m\to\infty$ leads to free boundary problems of Hele-Shaw type \cite{PQV:14,KP:18}; for growth rates that depend on space and time, see \cite{GKM:22}.

Random fluctuations of the growth rate, for instance $G=\gamma(1-\rho^2)+\sum_kb_k\dot\beta_k$ with independent Brownian motions $\beta_k$ and functions $b_k$ of the space variable, lead to linear multiplicative noise, which in physical models is often interpreted in the Stratonovich sense, that is, as $\sum_kb_k\rho\circ d\beta_k$, since this corresponds to the limit of fluctuations with vanishing correlation time. For noise of this form, the Stratonovich formulation is easily transformed into the It\^o formulation, since
\[\sum_kb_k\rho\circ d\beta_k=\sum_kb_k\rho\,d\beta_k+\frac12\sum_kb_k^2\rho\,dt.\]
The correction term is linear in $\rho$. If $\sum_kb_k^2$ is constant, then this term can be included in $F$, and our results apply directly; if $\sum_kb_k^2$ is a nonconstant Lipschitz continuous function of the space variable, then it can be treated by the same arguments. We therefore consider It\^o noise throughout this paper. Random external sources lead to additive noise, for which both formulations coincide. Both types of noise are covered by our assumptions, see Subsection~\ref{subsec:setting}. For linear multiplicative noise and nonnegative initial data, the solutions that we construct are nonnegative, see Proposition~\ref{prop:nonnegative}. Since additive noise does not preserve nonnegativity, we consider signed solutions, as is common in the variational approach to stochastic porous media equations \cite{BDPR:16}. For signed solutions, the reaction term $u-u^3$ is bistable, with the stable equilibria $\pm1$ and the unstable equilibrium $0$, so that \eqref{eq:main} with $F(u)=\gamma(u-u^3)$ is an Allen-Cahn equation whose diffusion degenerates at the unstable equilibrium. Allen-Cahn equations with nonlinear diffusion arise as scaling limits of interacting particle systems \cite{EFHPS:22-1,FMST:23}, see also \cite{AH:10,EFHPS:22,EHP:24}.

\subsection{Related literature}\label{subsec:literature}

Stochastic porous media equations have been studied extensively. The variational approach goes back to Pardoux \cite{P:75} and Krylov and Rozovski\u{\i} \cite{KR:79}; it uses the Gelfand triple $L^{m+1}(U)\subset H^{-1}(U)\subset(L^{m+1}(U))^*$, in which the porous medium operator is monotone. We refer to the monographs \cite{PR:07,LR:15,BDPR:16}, to \cite{K:06,DPRRW:06,RRW:07,BDPR:08,BDPR:09,G:12,GT:14} for existence and uniqueness results, to \cite{GR:17,BGW:22,CGT:24} for the regularity of solutions, and to the survey \cite{CGT:25}. Multiplicative noise of Nemytskii type is, in general, not Lipschitz continuous in $H^{-1}(U)$; for such noise, entropy and kinetic solutions have been developed in \cite{DHV:16,GH:18,DGG:19,DGT:20}, and martingale solutions for space-time white noise in one space dimension have been constructed in \cite{DGG2020}; for conservative gradient noise, see \cite{DG:20,FG:19}. In the variational setting, lower-order terms can be included if they are monotone or locally monotone, see \cite{LR:10,BLZ:14,RSZ:24,RSZ:26,KM:24,AV:24}. Non-monotone stochastic porous media equations have been studied in \cite{RW:08,GLR:11}; in \cite{GLR:11}, the perturbation of the porous medium operator is linear; for reaction-diffusion equations with linear diffusion, nonlinearities of high order are discussed in \cite[Remark 3.11]{GLR:11}. Gess and Hofmanov\'a \cite[Section 1]{GH:18} remark that their $L^1$-approach to stochastic porous medium equations on the torus with $m>2$, which is based on kinetic solutions, extends to weakly monotone reaction terms of class $C^2$, but they do not include a proof. Their setting covers neither Dirichlet boundary conditions nor the range $1<m\le2$. The difficulty for \eqref{eq:main} is that the one-sided bound on $F$ controls the reaction term in $L^2(U)$, but, in general, not in $H^{-1}(U)$, see Remark~\ref{rem:coercivity}, whereas the porous medium operator is monotone in $H^{-1}(U)$, but not in $L^2(U)$.

Stochastic Allen-Cahn equations with linear diffusion are classical, see e.g.\ \cite{F:95,C:03,DPD:03,HRW:12}. For $L^p$-estimates for semilinear stochastic partial differential equations with monotone polynomial nonlinearities, see \cite{NS:20-2}; for reaction-diffusion equations with transport noise, see \cite{AV:24-1}; and for stochastic Allen-Cahn equations with singular potentials, see \cite{BOS:22,SZ:24}. Allen-Cahn equations with nonlinear, non-degenerate diffusion and their sharp interface limits have been studied in \cite{EFHPS:22}, and in the presence of noise in \cite{EHL:18,EHP:24}; for degenerate diffusion in the deterministic case, see \cite{AH:10,F:99-1}. Deterministic porous medium equations with reaction terms have been studied, for instance, in \cite{ACP:82,SGM:94,SGM:97,HKLM:08,DQZ:20}.

Stochastic systems with porous medium diffusion include the stochastic Klausmeier system \cite{HT:24} and stochastic chemotaxis systems \cite{MHZ:25,WLH:25,JLW:26}, for which martingale solutions have been constructed. For the stochastic Klausmeier system in one space dimension, pathwise uniqueness and the existence of a unique strong solution have also been proved in \cite{HT:24}. For the deterministic Keller-Segel model with degenerate diffusion, see \cite{BCL:09}. For stochastic Keller-Segel systems, the existence of martingale solutions, pathwise uniqueness and the existence of strong solutions have been established in \cite{HMT:22,MHT:26,CZZ:25}, and in \cite{HJMR:26} for a system with logistic source. A stochastic Schauder-Tychonoff type theorem \cite{HT:24,HKT:26,HHF:26} yields martingale solutions to stochastic porous medium equations with sublinear, non-Lipschitz perturbations in one space dimension \cite{HKT:26}. A degenerate aggregation-diffusion equation with logistic reaction term is treated in \cite{BMT:25}.

\subsection{Setting and main results}\label{subsec:setting}

Throughout, $\{W_t\}_{t\ge 0}$ is a cylindrical Wiener process in a separable Hilbert space $S$, defined on a filtered probability space $(\Omega,\Fcal,\{\Fcal_t\}_{t\ge 0},\P)$ that satisfies the usual conditions. We impose homogeneous Dirichlet boundary conditions; accordingly, $H^{-1}(U)$ denotes the dual space of $H^1_0(U)$, and $\<\cdot,\cdot\>$ denotes the dual pairing between $H^{-1}(U)$ and $H^1_0(U)$. We equip $H^1_0(U)$ with the norm $\|\nabla\cdot\|_{L^2}$. For $v\in H^{-1}(U)$, let $(-\Delta)^{-1}v\in H^1_0(U)$ be the solution $\varphi$ to the elliptic equation $-\Delta\varphi=v$ with homogeneous Dirichlet boundary conditions, and let $(w_1,w_2)_{-1}:=\<w_1,(-\Delta)^{-1}w_2\>$, $w_1,w_2\in H^{-1}(U)$, denote the inner product of $H^{-1}(U)$, so that
\[\|v\|_{-1}^2:=\|v\|_{H^{-1}}^2=\<v,(-\Delta)^{-1}v\>=\int_U|\nabla(-\Delta)^{-1}v|^2\,dx.\]
For a Hilbert space $H$, let $L_2(S,H)$ denote the space of Hilbert-Schmidt operators from $S$ to $H$. We write $x\vee y$ and $x\wedge y$ for the maximum and the minimum of $x,y\in\R$, and $\lesssim$ for an inequality that holds up to a multiplicative constant, which does not depend on the functions involved.

We fix $p>2$, which is the integrability exponent of the initial datum. The reaction function $F\colon\R\to\R$ and the noise coefficient $B\colon L^2(U)\to L_2(S,L^2(U))$ are subject to the following assumptions, the last two of which are only needed for pathwise uniqueness and strong solutions.

\begin{assumption}\label{ass:f}
The function $F$ is continuous, and there exist $\gamma,C_F\ge0$ and $\ell\ge1$ with $2\ell\le p$ such that
\[F(r)r\le\gamma r^2\quad\text{and}\quad|F(r)|\le C_F\big(1+|r|^\ell\big),\quad\text{for every }r\in\R.\]
\end{assumption}

\begin{assumption}\label{ass:noise-L2}
Assume that
\begin{enumerate}
\item $\|B(u)\|_{L_2(S,L^2)}\lesssim 1+\|u\|_{L^2}$, for every $u\in L^2(U)$.
\item
$\|B(u)-B(v)\|_{L_2(S,L^2)}\lesssim\|u-v\|_{L^2}$, for every $u,v\in L^2(U)$.
\end{enumerate}
\end{assumption}

\begin{assumption}\label{ass:noise-L6}
Let $\{e_k\}_{k\in\N}$ be an orthonormal basis of $S$. Assume that there exist $C_B\ge0$ and a nonnegative function $h\in L^p(U)$ such that for every $v\in L^2(U)$,
\[\sum_{k\in\N}|(B(v)e_k)(x)|^2\le h(x)^2+C_B|v(x)|^2\quad\text{for a.e. }x\in U\]
(the left-hand side does not depend on the choice of basis).
\end{assumption}

\begin{assumption}\label{ass:noise-H-1}
Assume that
\[\|B(u)-B(v)\|_{L_2(S,H^{-1})}\lesssim\|u-v\|_{H^{-1}},\quad\text{for every }u,v\in L^2(U).\]
\end{assumption}

\begin{assumption}\label{ass:f-uniqueness}
Assumption~\ref{ass:f} holds with $\ell\ge\frac{m+1}{2}$, the function $F$ is differentiable at zero, and for every $r,s\in\R$,
\[\big|F(r)-F(s)-F'(0)(r-s)\big|\le C_F\big(|r|\vee|s|\big)^{\frac{m-1}{2}}\big(1+|r|\vee|s|\big)^{\ell-\frac{m+1}{2}}|r-s|.\]
\end{assumption}

\medskip
\noindent\emph{The reaction function.} Since $F$ is continuous, the one-sided bound in Assumption~\ref{ass:f} implies that $F(0)=0$. In the notation of Subsection~\ref{subsec:physics}, it states that the growth rate is bounded from above,
\[\frac{F(r)}{r}\le\gamma,\quad\text{for every }r\neq0.\]

Assumption~\ref{ass:f-uniqueness} compares $F$ with its linear part $r\mapsto F'(0)r$ at zero. It implies that $F$ is locally Lipschitz continuous. To see what it means, let $s=0$. Then, with a constant $C>0$,
\[|F(r)-F'(0)r|\le\begin{cases}C|r|^{\frac{m+1}{2}},&\text{if }|r|\le1,\\ C|r|^\ell,&\text{if }|r|>1.\end{cases}\]
The bound for large $r$ is already contained in Assumption~\ref{ass:f}. The important part is the bound for small $r$: at zero, where the porous medium operator degenerates, the nonlinear part of $F$ has to vanish sufficiently fast.

If $F$ is continuously differentiable and $\ell\ge\frac{m+1}{2}$, then it suffices to check that
\[|F'(r)-F'(0)|\le C_F|r|^{\frac{m-1}{2}}(1+|r|)^{\ell-\frac{m+1}{2}},\quad\text{for every }r\in\R.\]
Examples are given in Example~\ref{ex:reaction} below.

\medskip
\noindent\emph{The role of the linear part.} We prove pathwise uniqueness by an estimate in $H^{-1}(U)$, for which we split
\[F(r)=F'(0)r+\big(F(r)-F'(0)r\big).\]
The linear part is Lipschitz continuous in $H^{-1}(U)$, and is treated by a Gronwall argument. The nonlinear part is not Lipschitz continuous in $H^{-1}(U)$, and has to be absorbed into the porous medium dissipation. This is where Assumption~\ref{ass:f-uniqueness} is used.

In fact, nonlinear functions are not even continuous in $H^{-1}(U)$. More precisely, let $g\colon\R\to\R$ be continuous, and suppose that $u\mapsto g(u)$ is continuous on bounded subsets of $L^\infty(U)$ with respect to the norm of $H^{-1}(U)$. Then $g$ is affine. To see this, let $x,y\in\R$ and $\vartheta\in(0,1)$, choose measurable sets $E_n\subset U$, $n\in\N$, such that $\mathbf{1}_{E_n}\rightharpoonup\vartheta$ weakly in $L^2(U)$, and consider the oscillating functions
\[u_n:=x\mathbf{1}_{E_n}+y\mathbf{1}_{U\setminus E_n}.\]
Weakly in $L^2(U)$, and hence strongly in $H^{-1}(U)$, we have
\[u_n\to\vartheta x+(1-\vartheta)y\quad\text{and}\quad g(u_n)\to\vartheta g(x)+(1-\vartheta)g(y).\]
By the continuity of $u\mapsto g(u)$, the second limit is equal to $g(\vartheta x+(1-\vartheta)y)$, so that $g$ is affine.

\medskip
\noindent\emph{The noise.} The following three types of noise are typical.
\begin{itemize}
\addtolength{\itemsep}{4pt}
\item \emph{Additive noise.} Let $B(u)=B_0$ for every $u$, with a fixed $B_0\in L_2(S,L^2(U))$ such that
\[h:=\Big(\sum_{k\in\N}|B_0e_k|^2\Big)^{1/2}\in L^p(U).\]
Then Assumptions~\ref{ass:noise-L2}, \ref{ass:noise-L6} and~\ref{ass:noise-H-1} hold, with $C_B=0$.
\item \emph{Linear multiplicative noise.} As in Subsection~\ref{subsec:physics}, let
\[B(u)e_k=b_ku,\quad k\in\N,\qquad\text{with}\quad\sum_{k\in\N}\|b_k\|_{W^{1,\infty}}^2<\infty.\]
Then Assumptions~\ref{ass:noise-L2}, \ref{ass:noise-L6} and~\ref{ass:noise-H-1} hold, with $h=0$. For Assumption~\ref{ass:noise-H-1}, note that the multiplication by a function $b\in W^{1,\infty}(U)$ is a bounded operator on $H^1_0(U)$, and hence, by duality, on $H^{-1}(U)$, with norm bounded by a constant times $\|b\|_{W^{1,\infty}}$.
\item \emph{Noise of Nemytskii type.} Let $\sigma\colon\R\to\R$ be Lipschitz continuous, and let
\[B(u)e_k=b_k\sigma(u),\quad k\in\N,\qquad\text{with}\quad\sum_{k\in\N}\|b_k\|_{L^\infty}^2<\infty.\]
Then Assumptions~\ref{ass:noise-L2} and~\ref{ass:noise-L6} hold, with a constant function $h$. Assumption~\ref{ass:noise-H-1}, however, fails in general, since $u\mapsto\sigma(u)$ is not continuous in $H^{-1}(U)$ unless $\sigma$ is affine, as we have just seen.
\end{itemize}

Part (i) of Assumption~\ref{ass:noise-L2} is stated only for convenience. It follows from part (ii), with a constant that depends on $B(0)$. It also follows from Assumption~\ref{ass:noise-L6}, since
\[\|B(v)\|_{L_2(S,L^2)}^2=\int_U\sum_{k\in\N}|B(v)e_k|^2\,dx.\]

\begin{definition}\label{def:martingale-solution}
Let $T>0$ and let $\mu_0$ be a Borel probability measure on $L^p(U)$. A \emph{martingale solution} to \eqref{eq:main} on $[0,T]$ with initial distribution $\mu_0$ is a system $(\tilde\Omega,\tilde\Fcal,\{\tilde\Fcal_t\}_{t\in[0,T]},\tilde\P,\tilde W,\tilde u)$ such that
\begin{enumerate}[(i)]
\item $(\tilde\Omega,\tilde\Fcal,\{\tilde\Fcal_t\}_{t\in[0,T]},\tilde\P)$ is a filtered probability space satisfying the usual conditions, and $\tilde W$ is a cylindrical Wiener process in $S$ with respect to $\{\tilde\Fcal_t\}_{t\in[0,T]}$;
\item $\tilde u$ is an $\{\tilde\Fcal_t\}$-adapted process with continuous paths in $H^{-1}(U)$ such that, $\tilde\P$-a.s., $\tilde u\in L^\infty(0,T;L^p(U))\cap L^{m+1}((0,T)\times U)$, and the law of $\tilde u_0$ is $\mu_0$;
\item for every $\varphi\in\Tcal:=\{\varphi\in H^1_0(U):\Delta\varphi\in L^\infty(U)\}$ and every $t\in[0,T]$, $\tilde\P$-a.s.,
\begin{align*}
\<\tilde u_t,\varphi\>&=\<\tilde u_0,\varphi\>+\int_0^t\int_U\tilde u_s^{[m]}\Delta\varphi\,dx\,ds+\int_0^t\int_UF(\tilde u_s)\varphi\,dx\,ds\\
&\quad+\int_0^t\big(\varphi,B(\tilde u_s)\,d\tilde W_s\big)_{L^2},
\end{align*}
where $(\cdot,\cdot)_{L^2}$ denotes the inner product of $L^2(U)$.
\end{enumerate}
\end{definition}

Testing with $\varphi\in\Tcal$ rather than with $\varphi\in C_c^\infty(U)$ incorporates the homogeneous Dirichlet boundary condition for $\tilde u^{[m]}$, since $\varphi$ vanishes on $\partial U$ while its normal derivative need not. Note that $\Tcal\subset L^\infty(U)$: if $U\subset B(x_0,R)$, then the weak maximum principle yields $|\varphi(x)|\le\frac{1}{2d}\|\Delta\varphi\|_{L^\infty}(R^2-|x-x_0|^2)$ for a.e.\ $x\in U$ and every $\varphi\in\Tcal$.

\begin{theorem}\label{thm:main}
Let $m>1$ and $d\in\N$, let Assumptions~\ref{ass:f}, \ref{ass:noise-L2} and~\ref{ass:noise-L6} hold, and let $u_0\in L^p(\Omega;L^p(U))$ be $\Fcal_0$-measurable.
\begin{enumerate}[(i)]
\item For every $T>0$, equation \eqref{eq:main} has a martingale solution on $[0,T]$ with initial distribution the law of $u_0$, in the sense of Definition~\ref{def:martingale-solution}. Moreover, this solution satisfies $\tilde u^{[(m+1)/2]}\in L^2(0,T;H^1_0(U))$, $\tilde\P$-a.s.
\item Let, in addition, Assumptions~\ref{ass:noise-H-1} and~\ref{ass:f-uniqueness} hold, and, if $d\ge5$, let
\begin{equation}\label{eq:growth}
\ell\le\frac{m+1}{2}+\frac{m+p-1}{d-2}.
\end{equation}
Then for every $T>0$, there exists an $\{\Fcal_t\}$-adapted process $u$ on $(\Omega,\Fcal,\P)$ such that $(\Omega,\Fcal,\{\Fcal_t\},\P,W,u)$ is a martingale solution to \eqref{eq:main} on $[0,T]$ with $u(0)=u_0$, $\P$-a.s., and such that
\begin{equation}\label{eq:integrability}
|u|^{2\ell-m-1}\in L^1\big(0,T;L^{\frac{3\vee d}{2}}(U)\big),\quad\P\text{-a.s.}
\end{equation}
Pathwise uniqueness holds for martingale solutions to \eqref{eq:main} that satisfy \eqref{eq:integrability}. That is, \eqref{eq:main} has a unique probabilistically strong solution in the class given by \eqref{eq:integrability}.
\end{enumerate}
\end{theorem}

Let us comment on the two conditions in part (ii). Condition \eqref{eq:integrability} is what we need in the proof of pathwise uniqueness, see Proposition~\ref{prop:uniqueness}. Condition \eqref{eq:growth} guarantees that the solution that we construct satisfies \eqref{eq:integrability}, see Lemma~\ref{lem:integrability}. For $d\le4$, the only upper bound on $\ell$ is $2\ell\le p$. For $d\ge5$, \eqref{eq:growth} holds if $p$ is sufficiently large.

If $p$ is so large that
\begin{equation}\label{eq:unrestricted}
(3\vee d)(2\ell-m-1)\le2p,
\end{equation}
then every martingale solution satisfies \eqref{eq:integrability} by Definition~\ref{def:martingale-solution} (ii). In this case, pathwise uniqueness holds without restriction, that is, for all martingale solutions.

\begin{example}\label{ex:reaction}
Let $\gamma>0$. All reaction functions below satisfy Assumption~\ref{ass:f}, provided that $p\ge2\ell$. Hence, under the assumptions on the noise and on the initial datum, Theorem~\ref{thm:main} (i) holds for every $m>1$ and $d\in\N$ in each case.

For Theorem~\ref{thm:main} (ii), we have to check Assumption~\ref{ass:f-uniqueness} and, if $d\ge5$, condition \eqref{eq:growth}. In (a)--(d), the nonlinear part $F(r)-F'(0)r$ is a linear combination of powers. If $\ell_0$ denotes the lowest order of these powers, then Assumption~\ref{ass:f-uniqueness} holds if and only if
\[\ell_0\ge\frac{m+1}{2},\quad\text{that is,}\quad m\le2\ell_0-1.\]
\begin{enumerate}[(a)]
\addtolength{\itemsep}{4pt}
\item \emph{Allen-Cahn equation.} Let
\[F(u)=\gamma(u-u^3),\quad\text{so that}\quad\ell_0=\ell=3.\]
Then Assumption~\ref{ass:f-uniqueness} holds if and only if $m\le5$. Hence Theorem~\ref{thm:main} (ii) holds for every $1<m\le5$ if $d\le4$. If $d\ge5$, then \eqref{eq:growth} requires, in addition, that
\[p\ge\frac d2(5-m)-4.\]
For instance, let $1<m\le5$ and $p=6$, which is the smallest possible exponent. Then Theorem~\ref{thm:main} (ii) holds if $d\le5$ or $m\ge5-\frac{20}{d}$. By \eqref{eq:unrestricted}, pathwise uniqueness holds without restriction if $d\le3$ or $m\ge5-\frac{12}{d}$.
\item \emph{Growth rates that are affine in the pressure.} As in Subsection~\ref{subsec:physics}, let
\[F(u)=\gamma(u-cu^{[m]})\quad\text{with }c>0,\quad\text{so that}\quad\ell_0=\ell=m.\]
Then Assumption~\ref{ass:f-uniqueness} holds for every $m>1$. If $d\ge5$, then \eqref{eq:growth} requires that
\[p\ge\frac{(d-4)(m-1)}{2}.\]
Since $p\ge2m$, this bound holds automatically if $d\le8$. Hence Theorem~\ref{thm:main} (ii) holds for every $m>1$, subject to this bound if $d\ge9$.
\item \emph{Nagumo equation.} Let
\[F(u)=\gamma u(1-u)(u-\vartheta)\quad\text{with }\vartheta\in(0,1),\]
which models a strong Allee effect, see Subsection~\ref{subsec:physics}. Then $F'(0)=-\gamma\vartheta$, and
\[F(r)r\le\frac\gamma4(1-\vartheta)^2r^2,\qquad F(r)-F'(0)r=\gamma\big((1+\vartheta)r^2-r^3\big),\]
so that $\ell_0=2$ and $\ell=3$. Hence Assumption~\ref{ass:f-uniqueness} holds if and only if $m\le3$, and Theorem~\ref{thm:main} (ii) holds for every $1<m\le3$ if $d\le4$. If $d\ge5$, then the bound on $p$ is the same as in (a), since $\ell=3$ in both cases.
\item \emph{Differences of powers.} Let
\[F(u)=u^{[\ell_0]}-u^{[\ell]}\quad\text{with }1<\ell_0<\ell.\]
Then $F(r)r\le r^2$ and $F'(0)=0$. For $m\le2\ell_0-1$, Theorem~\ref{thm:main} (ii) holds if $d\le4$, and, under condition \eqref{eq:growth}, if $d\ge5$.
\item \emph{Semiconvex potentials.} Let $F=-V'$, where $V\in C^1(\R)$ satisfies $V'(0)=0$ and $|V'(r)|\le C(1+|r|^\ell)$ for every $r\in\R$ with some $\ell\ge1$, and where
\[r\mapsto V(r)+\frac\gamma2r^2\quad\text{is convex.}\]
Then $r\mapsto V'(r)+\gamma r$ is nondecreasing and vanishes at zero. Hence $(V'(r)+\gamma r)r\ge0$, that is, $F(r)r\le\gamma r^2$. Equivalently, $F(r)=\gamma r-q(r)$ with a continuous nondecreasing function $q$ such that $q(0)=0$. For instance, the double well potential
\[V(r)=\gamma\Big(\frac{r^4}{4}-\frac{r^2}{2}\Big)\]
yields $q(r)=\gamma r^3$, that is, the Allen-Cahn equation in (a).
\end{enumerate}
\end{example}

\begin{remark}[Reaction terms of lower order]\label{rem:RSZ}
If $F$ is of lower order compared with the porous medium operator, then \eqref{eq:main} can also be treated by the theory of stochastic evolution equations with fully local monotone coefficients of R\"ockner, Shang and Zhang \cite{RSZ:24}, see also the correction \cite{RSZ:26}. To the best of our knowledge, this has not been observed before. More precisely, let Assumptions~\ref{ass:f} and~\ref{ass:noise-H-1} hold with
\begin{equation}\label{eq:RSZ}
\ell<m\quad\text{and}\quad\frac{2(3\vee d)}{(3\vee d)+2}\,\ell\le m+1.
\end{equation}
For $F(u)=\gamma(u-u^3)$ with $\gamma>0$, this means that $m>3$ and, if $d\ge5$, that $m\ge5-\frac{12}{d+2}$.

Under these conditions, \cite[Corollary 2.7]{RSZ:24} yields the existence of probabilistically weak solutions for every deterministic initial datum in $H^{-1}(U)$. If, in addition, Assumption~\ref{ass:f-uniqueness} holds with the same $\ell$, then \cite[Theorem 2.6]{RSZ:24} yields pathwise uniqueness, and thus a unique probabilistically strong solution. The correction \cite{RSZ:26} modifies parts of the proof of this theorem, but not its statement.

Let us verify the conditions of \cite{RSZ:24}. We use the Gelfand triple
\[L^{m+1}(U)\subset H^{-1}(U)\subset(L^{m+1}(U))^*,\]
whose first embedding is compact. The drift is $u\mapsto\Delta(u^{[m]})+F(u)$, and the coercivity exponent, in the notation of \cite{RSZ:24}, is $\alpha=m+1$. The main point is that $F$ is dominated by the porous medium dissipation in $H^{-1}(U)$. Indeed, by H\"older's inequality and the Sobolev embedding $H^1_0(U)\hookrightarrow L^{\frac{2(3\vee d)}{(3\vee d)-2}}(U)$, for $u,v\in L^{m+1}(U)$,
\begin{align*}
\big|(F(u),v)_{-1}\big|=\Big|\int_UF(u)(-\Delta)^{-1}v\,dx\Big|&\le C\|F(u)\|_{L^{\frac{2(3\vee d)}{(3\vee d)+2}}}\|v\|_{H^{-1}}\\
&\le C\big(1+\|u\|_{L^{m+1}}^\ell\big)\|v\|_{L^{m+1}},
\end{align*}
where the last step uses the second condition in \eqref{eq:RSZ}. This yields the conditions on the drift, as follows.
\begin{itemize}
\addtolength{\itemsep}{4pt}
\item \emph{Coercivity and growth.} Both conditions hold, since $\ell<m$ implies that $\ell+1<m+1$ and $\frac{\ell(m+1)}{m}<m+1$.
\item \emph{Hemicontinuity.} This follows from dominated convergence, since $r\mapsto r^{[m]}$ and $F$ are continuous.
\item \emph{Pseudo-monotonicity.} If $u_n\rightharpoonup u$ weakly in $L^{m+1}(U)$, then $u_n\to u$ in $H^{-1}(U)$, and the first inequality above yields $(F(u_n),u_n-u)_{-1}\to0$. The claim then follows from \eqref{eq:weighted-monotonicity}.
\item \emph{Fully local monotonicity.} This is only needed for pathwise uniqueness. Under Assumption~\ref{ass:f-uniqueness} with the same $\ell$, it follows from Step 2 of the proof of Proposition~\ref{prop:uniqueness}, since the second condition in \eqref{eq:RSZ} is equivalent to $\frac{3\vee d}{2}(2\ell-m-1)\le m+1$.
\end{itemize}
The conditions on the noise follow from Assumption~\ref{ass:noise-H-1}.
\end{remark}

\begin{remark}[Failure of coercivity]\label{rem:coercivity}
For reaction terms of higher order, the coercivity condition of \cite{RSZ:24} can fail in this Gelfand triple. For example, let
\[F(r)=\gamma(r-r^{[\ell]})\quad\text{with }\gamma>0\text{ and }\ell>m.\]
We claim that, for every $d\in\N$, there exists $v\in L^\infty(U)$ such that
\begin{equation}\label{eq:wrong-sign}
(v^{[\ell]},v)_{-1}<0.
\end{equation}
Thus the term $-\gamma u^{[\ell]}$, which is dissipative in $L^2(U)$, can have the wrong sign in $H^{-1}(U)$. For $u=Rv$ with $R\to\infty$, its contribution
\[-\gamma(u^{[\ell]},u)_{-1}=\gamma R^{\ell+1}\big|(v^{[\ell]},v)_{-1}\big|\]
grows faster than the porous medium dissipation, which is of order $R^{m+1}$. Hence the coercivity condition fails for this $F$.

To prove the claim, we use oscillating functions again. Choose $M>1$ and $\vartheta\in(0,1)$ such that
\[\vartheta M<1-\vartheta<\vartheta M^\ell,\]
and measurable sets $E_n\subset U$, $n\in\N$, such that $\mathbf{1}_{E_n}\rightharpoonup\vartheta$ weakly in $L^2(U)$, and let $u_n:=M\mathbf{1}_{E_n}-\mathbf{1}_{U\setminus E_n}$. Then, weakly in $L^2(U)$, and hence strongly in $H^{-1}(U)$,
\[u_n\to\vartheta M-(1-\vartheta)<0\quad\text{and}\quad u_n^{[\ell]}\to\vartheta M^\ell-(1-\vartheta)>0.\]
The limits are constants of opposite sign, so that $(u_n^{[\ell]},u_n)_{-1}$ converges to a negative number, and \eqref{eq:wrong-sign} holds for $v=u_n$ with $n$ sufficiently large. For $\ell=m$, the same argument shows that the coercivity condition can hold only if $\gamma$ is sufficiently small.

Theorem~\ref{thm:main} covers, in particular, the case $\ell\ge m$. For $F(u)=\gamma(u-u^3)$, this is the case $1<m\le3$. Here, our a priori estimates do not rely on a domination of $F$ in $H^{-1}(U)$, but on the $L^p(U)$-estimates of Lemma~\ref{lem:Lq}, which use only the one-sided bound $F(r)r\le\gamma r^2$. Moreover, Theorem~\ref{thm:main} (i) holds for all $m>1$ and $d\in\N$, and does not require Assumption~\ref{ass:noise-H-1}.
\end{remark}

Let us comment on the proof of Theorem~\ref{thm:main}. Since the nonlinearity $F$ is, in general, not dominated by the porous medium operator in $H^{-1}(U)$, \eqref{eq:main} is, in general, not covered by the theory of (locally) monotone stochastic evolution equations, see Remark~\ref{rem:RSZ} for an exceptional case. We use estimates in $L^2(U)$ and $L^p(U)$ for the existence, and in $H^{-1}(U)$ for the uniqueness of solutions. We approximate the porous medium operator by its Yosida approximation in $H^{-1}(U)$, as in \cite{BDPR:16}, the function $r\mapsto r^{[m]}$ by its Yosida approximation, and $F$ by piecewise affine functions. For the approximating equations, we prove a priori estimates that are uniform in all approximation parameters, see Lemmas~\ref{lem:L2} and~\ref{lem:Lq}. Spatial compactness is obtained from a fractional Sobolev estimate of Stroock-Varopoulos type, see Proposition~\ref{runst1} and Lemma~\ref{lem:fractional}. The Stroock-Varopoulos inequality originates from \cite{V:85,stroock}, see also \cite{CG:03}, and inequalities of this type are frequently used for porous medium equations \cite{dPQRV:12,DGG2020,HT:24}; for the regularity of solutions to porous medium equations, see also \cite{E:05,G:21,BGW:22}. Martingale solutions are then constructed by means of the Skorokhod-Jakubowski representation theorem \cite{J:97}, see also \cite{BO:11,BM:13}. Pathwise uniqueness is proved in $H^{-1}(U)$, following the classical approach for the deterministic porous medium equation \cite{BC:79}. Here, a weighted Cauchy-Schwarz inequality allows us to absorb $F(u)-F'(0)u$ into the porous medium dissipation; this argument requires Assumption~\ref{ass:f-uniqueness}, see Remark~\ref{rem:m-large}. The weight is controlled by the gradient term in the $L^p$-estimate of Lemma~\ref{lem:Lq}, see Lemma~\ref{lem:integrability}. Finally, strong solutions are obtained by the criterion of Gy\"ongy and Krylov \cite{GK:96}, see also \cite{H:13-1,BFH:18}, and \cite{O:04,RSZ:08} for the Yamada-Watanabe theorem in infinite dimensions.

The paper is organized as follows. In Section~\ref{sec:heuristics}, we derive the a priori estimates formally. Section~\ref{sec:proof} contains the proof of Theorem~\ref{thm:main}: the approximating equations are introduced at the beginning of Section~\ref{sec:proof}, the a priori estimates are proved in Subsection~\ref{subsec:apriori}, tightness in Subsection~\ref{subsec:tightness}, the passage to the limit in Subsection~\ref{subsec:limit}, and pathwise uniqueness and the existence of strong solutions in Subsection~\ref{subsec:uniqueness}. Appendix~\ref{app:A} contains the Stroock-Varopoulos type estimate and further inequalities.

\section{Heuristics}\label{sec:heuristics}

If we apply It\^o's formula formally to $\|u_t\|_{-1}^2$, then the porous medium term has a favorable sign, whereas the reaction term yields
\[2\int_0^t\int_UF(u_s)(-\Delta)^{-1}u_s\,dx\,ds,\]
which is not controlled by the one-sided bound $F(r)r\le\gamma r^2$. We therefore derive the a priori estimates in $L^p(U)$.

Testing \eqref{eq:main} formally with $|u|^{p-2}u$, i.e., applying It\^o's formula to $\|u_t\|_{L^p}^p$, yields
\begin{align*}
\|u_t\|_{L^p}^p&=\|u_0\|_{L^p}^p-p(p-1)m\int_0^t\int_U|u_s|^{m+p-3}|\nabla u_s|^2\,dx\,ds\\
&\quad+p\int_0^t\int_UF(u_s)|u_s|^{p-2}u_s\,dx\,ds\\
&\quad+\frac{p(p-1)}{2}\int_0^t\int_U|u_s|^{p-2}\sum_{k\in\N}|B(u_s)e_k|^2\,dx\,ds+M_t,
\end{align*}
where $M$ is a local martingale. The porous medium term has a favorable sign, and, in contrast to the $H^{-1}$ setting, the reaction term is bounded from above by $p\gamma\int_0^t\|u_s\|_{L^p}^p\,ds$. Under Assumption~\ref{ass:noise-L6}, the It\^o correction is bounded by $C\int_0^t(\|h\|_{L^p}^p+\|u_s\|_{L^p}^p)\,ds$, and the martingale term is controlled by the Burkholder-Davis-Gundy inequality, so that Gronwall's lemma yields a bound on
\[\E\sup_{t\in[0,T]}\|u_t\|_{L^p}^p+\E\int_0^T\big\|\nabla\big(u_t^{[(m+p-1)/2]}\big)\big\|_{L^2}^2\,dt\]
in terms of $\E\|u_0\|_{L^p}^p$, $\|h\|_{L^p}$, $m$, $p$, $T$, $\gamma$ and $C_B$. The same computation is valid for $p=2$, where the gradient term provides spatial regularity via Proposition~\ref{runst1} and, by the Poincar\'e inequality, a bound on $u$ in $L^{m+1}(\Omega\times(0,T)\times U)$. As $2\ell\le p$, the bound in $L^p(U)$ yields a bound on $F(u)$ in $L^2(U)$, and the gradient term for $p$ provides, under condition \eqref{eq:growth} if $d\ge5$, the integrability \eqref{eq:integrability} that is needed for uniqueness. These computations are made rigorous for an approximating equation in Lemmas~\ref{lem:L2} and~\ref{lem:Lq} below, which hold for every $m>1$ and every $d\in\N$. The same is true for the tightness result, Proposition~\ref{prop:tightness}, which relies on the Stroock-Varopoulos type inequality of Appendix~\ref{app:A}.

\section{Proof of Theorem \ref{thm:main}}\label{sec:proof}

Throughout this section, let Assumption~\ref{ass:f} hold. We approximate \eqref{eq:main} by equations with Lipschitz continuous coefficients in $L^2(U)$. The function $r\mapsto r^{[m]}$ is replaced by its Yosida approximation with parameter $\delta$, the resulting operator, after adding $\eps\Delta$, by its Yosida approximation with parameter $\eps$, and $F$ by a piecewise affine function with parameter $\lambda$.

Let $\beta(z):=z^{[m]}$. Denote by $\beta_\delta(z)$, $\delta>0$, the Yosida approximation of $\beta$, i.e.,
\[\beta_\delta(z):=\frac{1}{\delta}(z-j_\delta(z)),\]
where $y=j_\delta(z)$ is the unique solution to
\[y+\delta \beta(y)=z.\]
It is well known that $\beta_\delta(z)=\beta(j_\delta(z))$ and that $\beta_\delta$ is Lipschitz for every $\delta>0$, see e.g.\ \cite{B:10}.

Now, for $\eps>0$, $\delta>0$, let
\[G_{\eps,\delta}(v):=-\Delta(\beta_\delta(v)+\eps v),\quad v\in H^1_0(U).\]
For $v\in H^{-1}(U)$, denote by $w=J_{\eps,\delta}(v)\in H^1_0(U)$ the unique solution to
\[w+\eps G_{\eps,\delta}(w)=v,\quad\eps>0,\quad\delta>0.\]
Set
\[A_{\eps,\delta}(v):=\frac{1}{\eps}(J_{\eps,\delta}(v)-v)=-G_{\eps,\delta}(J_{\eps,\delta}(v)),\quad v\in H^{-1}(U).\]
The operator $A_{\eps,\delta}$ is Lipschitz in both $H^{-1}(U)$ and $L^2(U)$, see \cite[p.~25]{BDPR:16}. In $L^2(U)$, this can be seen as follows. Let $v_1,v_2\in L^2(U)$, $w_i:=J_{\eps,\delta}(v_i)$, $i=1,2$, and $z:=\beta_\delta(w_1)-\beta_\delta(w_2)+\eps(w_1-w_2)\in H^1_0(U)$. Since $\beta_\delta$ is nondecreasing and Lipschitz with constant $\frac1\delta$, we have $\eps|w_1-w_2|\le|z|$ and $(w_1-w_2)z\ge(\eps+\frac1\delta)^{-1}z^2$ pointwise. Testing $w_1-w_2-\eps\Delta z=v_1-v_2$ with $z$ and dropping the nonnegative term $\eps\|\nabla z\|_{L^2}^2$, we get $(\eps+\frac1\delta)^{-1}\|z\|_{L^2}^2\le\|v_1-v_2\|_{L^2}\|z\|_{L^2}$. Hence $\|w_1-w_2\|_{L^2}\le\frac1\eps\|z\|_{L^2}\le(1+\frac{1}{\eps\delta})\|v_1-v_2\|_{L^2}$, and $\|A_{\eps,\delta}(v_1)-A_{\eps,\delta}(v_2)\|_{L^2}\le\frac1\eps(2+\frac{1}{\eps\delta})\|v_1-v_2\|_{L^2}$.

We approximate $F$ by piecewise affine functions. For $\lambda>0$, let $F_\lambda\colon\R\to\R$ be the continuous function that coincides with $F$ at the finitely many points $i\lambda$ with $i\in\Z$ and $|i|\le\lambda^{-2}$, is affine between any two neighboring points of this form, and is constant to the left and to the right of all of them. In particular, $F_\lambda=0$ if $\lambda>1$.

We shall consider the following approximating equation for $\eps>0$, $\delta>0$, $\lambda>0$,
\begin{equation}\label{eq:approx}\begin{split}
&du_t^{\eps,\delta,\lambda}=A_{\eps,\delta}(u_t^{\eps,\delta,\lambda})\,dt+F_\lambda(u_t^{\eps,\delta,\lambda})\,dt+B(u_t^{\eps,\delta,\lambda})\,dW_t,\quad t>0,\\
&u^{\eps,\delta,\lambda}(0)=u_0.\end{split}
\end{equation}
Let Assumption~\ref{ass:noise-L2} hold and let $u_0\in L^2(\Omega;L^2(U))$ be $\Fcal_0$-measurable. Since $F_\lambda$ is Lipschitz by Lemma~\ref{lem:approx-operators} (i) below, and $A_{\eps,\delta}$ and $B$ are globally Lipschitz in $L^2(U)$, \eqref{eq:approx} has a unique strong solution $u^{\eps,\delta,\lambda}\in L^2(\Omega;C([0,T];L^2(U)))$, adapted to $\{\Fcal_t\}_{t\in [0,T]}$, see \cite{DPZ:14}.
In the sequel, we will suppress the dependence on the parameters in the solution if convenient.

\subsection{A priori estimates}\label{subsec:apriori}

Throughout this subsection, $\eps,\delta,\lambda>0$ are fixed, $u=u^{\eps,\delta,\lambda}$ denotes the solution to \eqref{eq:approx}, and we set\footnote{By Lemma~\ref{lem:fractional} below, $u-\zeta\to0$ in $L^2(\Omega\times(0,T)\times U)$ as $\eps,\delta\to0$.}
\[w_t:=J_{\eps,\delta}(u_t),\qquad\zeta_t:=j_\delta(w_t),\qquad t\in[0,T].\]
We write $C_U$ for the constant in the Poincar\'e inequality $\|v\|_{L^2}\le C_U\|\nabla v\|_{L^2}$, $v\in H^1_0(U)$, and $C_{\mathrm{BDG}}$ for the constant in the Burkholder-Davis-Gundy inequality $\E\sup_{r\le t}|M_r|\le C_{\mathrm{BDG}}\E[M]_t^{1/2}$ for continuous local martingales $M$ with $M_0=0$. We also set $\Psi_{\eps,\delta}(r):=\beta_\delta(r)+\eps r$, $r\in\R$.

\begin{lemma}\label{lem:approx-operators}
Let $\eps,\delta,\lambda>0$.
\begin{enumerate}[(i)]
\item The functions $j_\delta$ and $\beta_\delta$ are odd, nondecreasing and continuously differentiable, with $0<j_\delta'\le1$ and $0\le\beta_\delta'\le\delta^{-1}$. Moreover, $|j_\delta(r)|\le|r|$ and $|\beta_\delta(r)|\le\delta^{-1}|r|$ for all $r\in\R$. The function $F_\lambda$ is Lipschitz continuous, and
\[F_\lambda(r)r\le\gamma r^2\quad\text{and}\quad|F_\lambda(r)|\le2^\ell C_F\big(1+|r|^\ell\big),\quad\text{for every }r\in\R.\]
If $\lambda_n\to0$ and $r_n\to r$, then $F_{\lambda_n}(r_n)\to F(r)$.
\item Let $v\in L^2(U)$, $w:=J_{\eps,\delta}(v)$ and $\zeta:=j_\delta(w)$. Then $w,\Psi_{\eps,\delta}(w)\in H^1_0(U)$, $A_{\eps,\delta}(v)=\Delta\Psi_{\eps,\delta}(w)\in L^2(U)$, $\zeta,\zeta^{[(m+1)/2]}\in H^1_0(U)$, and
\begin{gather}
-(A_{\eps,\delta}(v),v)_{L^2}=\eps\|A_{\eps,\delta}(v)\|_{L^2}^2+\int_U(\beta_\delta'(w)+\eps)|\nabla w|^2\,dx,\label{eq:F-L2}\\
\beta_\delta'(w)|\nabla w|^2\ge m|\zeta|^{m-1}|\nabla\zeta|^2=\frac{4m}{(m+1)^2}\big|\nabla\big(\zeta^{[(m+1)/2]}\big)\big|^2\quad\text{a.e.\ in }U.\label{eq:F-grad}
\end{gather}
\item Let $\psi\in C^2(\R)$ be convex with $\psi''$ bounded and $\psi(0)=\psi'(0)=0$. Then for every $v\in L^2(U)$,
\begin{align*}
\int_U\psi(w)\,dx&\le\int_U\psi(v)\,dx,\\
-\int_U A_{\eps,\delta}(v)\psi'(v)\,dx&\ge\int_U\beta_\delta'(w)\psi''(w)|\nabla w|^2\,dx\ge0,
\end{align*}
where $w:=J_{\eps,\delta}(v)$.
\end{enumerate}
\end{lemma}

\begin{proof}
(i) The map $r\mapsto r+\delta\beta(r)$ is an odd $C^1$-bijection of $\R$ with derivative $1+\delta\beta'(r)\ge1$, where $\beta'(r)=m|r|^{m-1}$. Hence its inverse $j_\delta$ is odd and continuously differentiable with $j_\delta'=(1+\delta\beta'(j_\delta))^{-1}\in(0,1]$. Since $j_\delta(r)$ and $\beta(j_\delta(r))$ have the same sign as $r$, we have $|r|=|j_\delta(r)|+\delta|\beta(j_\delta(r))|$, so that $|j_\delta(r)|\le|r|$ and $|\beta_\delta(r)|=|\beta(j_\delta(r))|\le\delta^{-1}|r|$. Consequently, $\beta_\delta=\beta\circ j_\delta$ is odd and continuously differentiable with $\beta_\delta'=\beta'(j_\delta)(1+\delta\beta'(j_\delta))^{-1}\in[0,\delta^{-1})$. 

Since $F_\lambda$ is continuous and piecewise affine with finitely many pieces, and constant near $\pm\infty$, it is Lipschitz continuous. If $\lambda>1$, then $F_\lambda=0$, and the two bounds are trivial. Let $\lambda\le1$ and $r\ge0$; the case $r\le0$ is analogous. Let $y\ge0$ be the largest of the points $i\lambda$ in the definition of $F_\lambda$. If $r>y$, then $F_\lambda(r)=F(y)\le\gamma y\le\gamma r$. Otherwise, there exist neighboring points $y_1,y_2\ge0$ and $\sigma\in[0,1]$ with $r=\sigma y_1+(1-\sigma)y_2$ and $F_\lambda(r)=\sigma F(y_1)+(1-\sigma)F(y_2)\le\gamma r$, as $F(0)=0$ and $F(y_i)\le\gamma y_i$, $i=1,2$. This proves the first bound. In both cases, $|F_\lambda(r)|$ is bounded by the maximum of $|F|$ on $[0,r+1]$, as $y_1,y_2\le r+\lambda\le r+1$, and the second bound follows from
\[1+(1+r)^\ell\le1+2^{\ell-1}(1+r^\ell)\le2^\ell(1+r^\ell).\]
Finally, let $\lambda_n\to0$ and $r_n\to r$. As the largest of the points in the definition of $F_{\lambda_n}$ tends to infinity, for all sufficiently large $n$, $F_{\lambda_n}(r_n)$ is a convex combination of the values of $F$ at two points whose distance to $r_n$ is at most $\lambda_n$, and the last claim follows from the continuity of $F$.

(ii) By definition, $w\in H^1_0(U)$ satisfies $w-\eps\Delta\Psi_{\eps,\delta}(w)=v$. By (i), $\Psi_{\eps,\delta}$ is continuously differentiable with bounded derivative and $\Psi_{\eps,\delta}(0)=0$, so that $\Psi_{\eps,\delta}(w)\in H^1_0(U)$ with $\nabla\Psi_{\eps,\delta}(w)=\Psi_{\eps,\delta}'(w)\nabla w$, and $A_{\eps,\delta}(v)=\eps^{-1}(w-v)=\Delta\Psi_{\eps,\delta}(w)\in L^2(U)$.

Since $v=w-\eps A_{\eps,\delta}(v)$, we have $-(A_{\eps,\delta}(v),v)_{L^2}=-(A_{\eps,\delta}(v),w)_{L^2}+\eps\|A_{\eps,\delta}(v)\|_{L^2}^2$, and integration by parts yields
\[-(A_{\eps,\delta}(v),w)_{L^2}=\int_U\nabla\Psi_{\eps,\delta}(w)\cdot\nabla w\,dx=\int_U(\beta_\delta'(w)+\eps)|\nabla w|^2\,dx,\]
which proves \eqref{eq:F-L2}.

By (i), $\zeta=j_\delta(w)\in H^1_0(U)$ with $\nabla\zeta=j_\delta'(w)\nabla w$, and $\beta_\delta'(w)=\beta'(\zeta)j_\delta'(w)$. Since $0<j_\delta'\le1$, we get
\[\beta_\delta'(w)|\nabla w|^2=\frac{\beta'(\zeta)}{j_\delta'(w)}|\nabla\zeta|^2\ge m|\zeta|^{m-1}|\nabla\zeta|^2.\]
Let $g(r):=r^{[(m+1)/2]}$, so that $g\in C^1(\R)$ with $g'(r)=\frac{m+1}{2}|r|^{(m-1)/2}$. Since $|\zeta|^m=|\beta_\delta(w)|\le\delta^{-1}|w|$ by (i), we have $\zeta\in L^{2m}(U)\subset L^{m+1}(U)$, i.e., $g(\zeta)\in L^2(U)$; moreover, $|g'(\zeta)\nabla\zeta|^2\le\frac{(m+1)^2}{4m}\beta_\delta'(w)|\nabla w|^2\in L^1(U)$. A standard truncation argument (applying the chain rule with $C^1$-functions with bounded derivatives that coincide with $g$ on $[-K,K]$, and letting $K\to\infty$) shows that $g(\zeta)\in H^1_0(U)$ with $\nabla g(\zeta)=g'(\zeta)\nabla\zeta$. Hence
\[\big|\nabla\big(\zeta^{[(m+1)/2]}\big)\big|^2=\frac{(m+1)^2}{4}|\zeta|^{m-1}|\nabla\zeta|^2\le\frac{(m+1)^2}{4m}\beta_\delta'(w)|\nabla w|^2,\]
which is \eqref{eq:F-grad}.

(iii) Let $w:=J_{\eps,\delta}(v)$. As $\psi'$ is continuously differentiable with bounded derivative and $\psi'(0)=0$, we have $\psi'(w)\in H^1_0(U)$ with $\nabla\psi'(w)=\psi''(w)\nabla w$. By (ii),
\begin{align*}
\int_U\psi'(w)(v-w)\,dx&=-\eps\int_U\psi'(w)A_{\eps,\delta}(v)\,dx=\eps\int_U\nabla\Psi_{\eps,\delta}(w)\cdot\nabla\psi'(w)\,dx\\
&=\eps\int_U\Psi_{\eps,\delta}'(w)\psi''(w)|\nabla w|^2\,dx\ge0.
\end{align*}
Note that $\psi(r)\le\frac12\|\psi''\|_\infty r^2$, so that all integrals are finite. By convexity, $\psi(v)\ge\psi(w)+\psi'(w)(v-w)$, and integrating over $U$ yields the first claim. Since $\psi'$ is nondecreasing, $-A_{\eps,\delta}(v)(\psi'(v)-\psi'(w))=\eps^{-1}(v-w)(\psi'(v)-\psi'(w))\ge0$. Integrating over $U$ and using the above identity and $\Psi_{\eps,\delta}'\ge\beta_\delta'\ge0$ yields the second claim.
\end{proof}

\begin{lemma}[$L^2$ estimate]\label{lem:L2}
Let Assumption~\ref{ass:noise-L2} hold and let $u_0\in L^2(\Omega;L^2(U))$ be $\Fcal_0$-measurable. Then there exists $C>0$, depending only on $m$, $T$, $\gamma$, $U$ and the constants in Assumption~\ref{ass:noise-L2}, such that for all $\eps,\delta,\lambda>0$,
\begin{multline*}
\E\sup_{t\in[0,T]}\|u_t\|_{L^2}^2+\E\int_0^T\Big(\eps\|A_{\eps,\delta}(u_t)\|_{L^2}^2+\int_U(\beta_\delta'(w_t)+\eps)|\nabla w_t|^2\,dx\Big)\,dt\\
\le C\big(1+\E\|u_0\|_{L^2}^2\big)
\end{multline*}
and
\begin{multline*}
\E\int_0^T\Big(\big\|\nabla\big(\zeta_t^{[(m+1)/2]}\big)\big\|_{L^2}^2+\int_U|\zeta_t|^{m+1}\,dx+\delta\int_U|\zeta_t|^{2m}\,dx+\eps\|w_t\|_{L^2}^2\Big)\,dt\\
\le C\big(1+\E\|u_0\|_{L^2}^2\big).
\end{multline*}
\end{lemma}

\begin{proof}
By Assumption~\ref{ass:noise-L2}, there exists $K\ge0$ such that $\|B(v)\|_{L_2(S,L^2)}^2\le K(1+\|v\|_{L^2}^2)$ for every $v\in L^2(U)$. By It\^o's formula for $\|u_t\|_{L^2}^2$, see \cite{DPZ:14},
\begin{align*}
\|u_t\|_{L^2}^2&=\|u_0\|_{L^2}^2+2\int_0^t\big(A_{\eps,\delta}(u_s)+F_\lambda(u_s),u_s\big)_{L^2}\,ds\\
&\quad+\int_0^t\|B(u_s)\|_{L_2(S,L^2)}^2\,ds+M_t,
\end{align*}
where $M_t:=2\int_0^t(u_s,B(u_s)\,dW_s)_{L^2}$ is a continuous local martingale. Let
\[\Dcal_s:=\eps\|A_{\eps,\delta}(u_s)\|_{L^2}^2+\int_U(\beta_\delta'(w_s)+\eps)|\nabla w_s|^2\,dx,\]
which is nonnegative by Lemma~\ref{lem:approx-operators} (i). By \eqref{eq:F-L2} and since $F_\lambda(u_s)u_s\le\gamma u_s^2$ by Lemma~\ref{lem:approx-operators} (i),
\[\|u_t\|_{L^2}^2+2\int_0^t\Dcal_s\,ds\le\|u_0\|_{L^2}^2+(2\gamma+K)\int_0^t\|u_s\|_{L^2}^2\,ds+Kt+M_t.\]
Fix $t\in[0,T]$. As $\Dcal\ge0$, this inequality holds with $t$ replaced by any $s\in[0,t]$ and with the right-hand side replaced by
\[R_t:=\|u_0\|_{L^2}^2+(2\gamma+K)\int_0^t\|u_r\|_{L^2}^2\,dr+Kt+\sup_{r\le t}|M_r|.\]
Hence $\sup_{s\le t}\|u_s\|_{L^2}^2\le R_t$ and $2\int_0^t\Dcal_s\,ds\le R_t$. The quadratic variation of $M$ satisfies
\begin{align*}
[M]_t&=4\int_0^t\sum_{k\in\N}(u_s,B(u_s)e_k)_{L^2}^2\,ds\le4\int_0^t\|u_s\|_{L^2}^2\|B(u_s)\|_{L_2(S,L^2)}^2\,ds\\
&\le4K\int_0^t\|u_s\|_{L^2}^2\big(1+\|u_s\|_{L^2}^2\big)\,ds.
\end{align*}
By the Burkholder-Davis-Gundy inequality and Young's inequality,
\begin{align*}
\E\sup_{r\le t}|M_r|&\le2C_{\mathrm{BDG}}\,\E\bigg[\Big(\sup_{s\le t}\|u_s\|_{L^2}^2\Big)^{1/2}\Big(K\int_0^t\big(1+\|u_s\|_{L^2}^2\big)\,ds\Big)^{1/2}\bigg]\\
&\le\frac14\E\sup_{s\le t}\|u_s\|_{L^2}^2+4C_{\mathrm{BDG}}^2K\,\E\int_0^t\big(1+\|u_s\|_{L^2}^2\big)\,ds.
\end{align*}
Let $\Phi(t):=\E\sup_{s\le t}\|u_s\|_{L^2}^2$, which is finite, since $u\in L^2(\Omega;C([0,T];L^2(U)))$. Taking expectations in $\sup_{s\le t}\|u_s\|_{L^2}^2\le R_t$, we obtain
\[\frac34\Phi(t)\le\E\|u_0\|_{L^2}^2+\big(2\gamma+K+4C_{\mathrm{BDG}}^2K\big)\int_0^t\Phi(s)\,ds+\big(K+4C_{\mathrm{BDG}}^2K\big)T,\quad t\in[0,T],\]
and Gronwall's lemma yields $\Phi(T)\le C(1+\E\|u_0\|_{L^2}^2)$. Taking expectations in $2\int_0^T\Dcal_s\,ds\le R_T$ and using the bound on $\Phi(T)$ proves the first claim.

For the second claim, the bound on the gradient term follows from \eqref{eq:F-grad}. By the Poincar\'e inequality,
\begin{align*}
\int_U|\zeta_t|^{m+1}\,dx=\big\|\zeta_t^{[(m+1)/2]}\big\|_{L^2}^2&\le C_U^2\big\|\nabla\big(\zeta_t^{[(m+1)/2]}\big)\big\|_{L^2}^2,\\
\eps\|w_t\|_{L^2}^2&\le C_U^2\,\eps\int_U|\nabla w_t|^2\,dx.
\end{align*}
Moreover, $|\zeta_t|^m=|\beta_\delta(w_t)|$, where $\beta_\delta(w_t)\in H^1_0(U)$ with $\nabla\beta_\delta(w_t)=\beta_\delta'(w_t)\nabla w_t$. As $\delta\beta_\delta'\le1$ by Lemma~\ref{lem:approx-operators} (i), the Poincar\'e inequality yields
\[\delta\int_U|\zeta_t|^{2m}\,dx\le C_U^2\,\delta\int_U\beta_\delta'(w_t)^2|\nabla w_t|^2\,dx\le C_U^2\int_U\beta_\delta'(w_t)|\nabla w_t|^2\,dx.\]
Hence the second claim follows from the first one.
\end{proof}

\begin{lemma}[$L^p$ estimate]\label{lem:Lq}
Let Assumptions~\ref{ass:noise-L2} and~\ref{ass:noise-L6} hold and let $u_0\in L^p(\Omega;L^p(U))$ be $\Fcal_0$-measurable. Then $\zeta_t^{[(m+p-1)/2]}\in H^1_0(U)$ for a.e.\ $t\in[0,T]$, $\P$-a.s., and there exists $C>0$, depending only on $m$, $p$, $T$, $\gamma$, $C_B$ and $\|h\|_{L^p}$, such that for all $\eps,\delta,\lambda>0$,
\[\E\sup_{t\in[0,T]}\|u_t\|_{L^p}^p+\E\int_0^T\big\|\nabla\big(\zeta_t^{[(m+p-1)/2]}\big)\big\|_{L^2}^2\,dt\le C\big(1+\E\|u_0\|_{L^p}^p\big).\]
\end{lemma}

\begin{proof}
\emph{Step 1: truncation.} For $N\in\N$, let $\psi_N\in C^2(\R)$ be the even function given by $\psi_N(r):=|r|^p$ for $|r|\le N$ and
\[\psi_N(r):=N^p+pN^{p-1}(|r|-N)+\tfrac12p(p-1)N^{p-2}(|r|-N)^2\quad\text{for }|r|>N.\]
Then $\psi_N$ is convex, $\psi_N(0)=\psi_N'(0)=0$, and $0\le\psi_N''\le p(p-1)N^{p-2}$, so that $\psi_N(r)\le\frac12p(p-1)N^{p-2}r^2$. Moreover, for all $r\in\R$ and $\chi\ge0$,
\begin{enumerate}[(a)]
\item $\psi_N(r)\le|r|^p$, and $\psi_N(r)\uparrow|r|^p$ as $N\uparrow\infty$;
\item $r\psi_N'(r)\le p\psi_N(r)$;
\item $\psi_N''(r)\le p(p-1)\psi_N(r)^{1-2/p}$ and $\psi_N''(r)r^2\le p(p-1)\psi_N(r)$;
\item $|\psi_N'(r)|\chi\le p\big(\psi_N(r)+\chi^p\big)$.
\end{enumerate}
Indeed, for $|r|\le N$, (b) and the first inequality in (c) hold with equality, and the second inequality in (c) follows from $\psi_N''(r)r^2=p(p-1)|r|^p$. For $|r|=N+s$ with $s>0$, we have
\begin{align*}
r\psi_N'(r)&=pN^p+p^2N^{p-1}s+p(p-1)N^{p-2}s^2,\\
p\psi_N(r)&=pN^p+p^2N^{p-1}s+\tfrac12p^2(p-1)N^{p-2}s^2,\\
\psi_N''(r)r^2&=p(p-1)\big(N^p+2N^{p-1}s+N^{p-2}s^2\big),
\end{align*}
so that (b) and the second inequality in (c) follow from $p\ge2$, and the first inequality in (c) follows from $\psi_N''(r)=p(p-1)N^{p-2}$ and $\psi_N(r)\ge N^p$. By Taylor's formula and since $\frac{d^2}{dr^2}r^p\ge p(p-1)N^{p-2}$ for $r\ge N$, we have $\psi_N(r)\le|r|^p$; moreover, $\partial_N\psi_N(r)=\frac12p(p-1)(p-2)N^{p-3}(|r|-N)^2\ge0$ for $N<|r|$, which yields (a). For (d), if $|r|\ge\chi$, then $|\psi_N'(r)|\chi\le r\psi_N'(r)\le p\psi_N(r)$ by (b); if $|r|<\chi$, then $|\psi_N'(r)|\chi\le\psi_N'(\chi)\chi\le p\psi_N(\chi)\le p\chi^p$ by (b) and (a), since $\psi_N'$ is odd and nondecreasing.

\emph{Step 2: It\^o's formula.} The solution $u$ is an $L^2(U)$-valued It\^o process with drift $A_{\eps,\delta}(u_s)+F_\lambda(u_s)\in L^2(\Omega\times(0,T);L^2(U))$ and diffusion coefficient $B(u_s)$. For $n\in\N$, let $P_n$ be the orthogonal projection of $L^2(U)$ onto the span of the first $n$ elements of a fixed orthonormal basis of $L^2(U)$. As $\psi_N\in C^2(\R)$ has a bounded second derivative, the functional $v\mapsto\int_U\psi_N(P_nv)\,dx$ is twice continuously Fr\'echet differentiable on $L^2(U)$, with first derivative $P_n\psi_N'(P_nv)$ and second derivative $P_n\big(\psi_N''(P_nv)\,P_n(\cdot)\big)$, and these derivatives are uniformly continuous on bounded subsets of $L^2(U)$, as $P_n$ has finite rank. Hence It\^o's formula in $L^2(U)$, see \cite{DPZ:14}, applies to this functional. Letting $n\to\infty$, and using that $P_nv\to v$ in $L^2(U)$ for every $v\in L^2(U)$, that $\psi_N'$ is Lipschitz and that $\psi_N''$ is bounded and continuous, so that $\psi_N''(P_nu_s)\to\psi_N''(u_s)$ in measure on $U$, while $|P_nB(u_s)e_k|^2\to|B(u_s)e_k|^2$ in $L^1(U)$, we obtain, by Vitali's theorem and dominated convergence and, for the stochastic integrals, by convergence in probability,
\begin{align*}
\int_U\psi_N(u_t)\,dx&=\int_U\psi_N(u_0)\,dx+\int_0^t\int_U\psi_N'(u_s)\big(A_{\eps,\delta}(u_s)+F_\lambda(u_s)\big)\,dx\,ds\\
&\quad+\frac12\int_0^t\int_U\psi_N''(u_s)\sum_{k\in\N}|B(u_s)e_k|^2\,dx\,ds+M^N_t,
\end{align*}
where $M^N_t:=\int_0^t(\psi_N'(u_s),B(u_s)\,dW_s)_{L^2}$ is a continuous local martingale.

By Lemma~\ref{lem:approx-operators} (iii), $-\int_U\psi_N'(u_s)A_{\eps,\delta}(u_s)\,dx\ge\int_U\beta_\delta'(w_s)\psi_N''(w_s)|\nabla w_s|^2\,dx$. Since $\psi_N'(r)$ has the same sign as $r$, Lemma~\ref{lem:approx-operators} (i) and (b) yield $\psi_N'(u_s)F_\lambda(u_s)\le\gamma\psi_N'(u_s)u_s\le\gamma p\psi_N(u_s)$. By Assumption~\ref{ass:noise-L6}, (c) and Young's inequality,
\begin{align*}
\psi_N''(u_s)\sum_{k\in\N}|B(u_s)e_k|^2&\le p(p-1)\big(\psi_N(u_s)^{1-2/p}h^2+C_B\psi_N(u_s)\big)\\
&\le p(p-1)\big((1+C_B)\psi_N(u_s)+h^p\big).
\end{align*}
Hence, with $K_p:=\gamma p+\frac12p(p-1)(1+C_B)$,
\begin{align*}
&\int_U\psi_N(u_t)\,dx+\int_0^t\int_U\beta_\delta'(w_s)\psi_N''(w_s)|\nabla w_s|^2\,dx\,ds\\
&\le\int_U\psi_N(u_0)\,dx+K_p\int_0^t\int_U\psi_N(u_s)\,dx\,ds+\tfrac12p(p-1)\|h\|_{L^p}^pt+M^N_t.
\end{align*}

\emph{Step 3: BDG and Gronwall.} By Minkowski's inequality, Assumption~\ref{ass:noise-L6}, (b) and (d),
\begin{align*}
\Big(\sum_{k\in\N}(\psi_N'(u_s),B(u_s)e_k)_{L^2}^2\Big)^{1/2}&\le\int_U|\psi_N'(u_s)|\Big(\sum_{k\in\N}|B(u_s)e_k|^2\Big)^{1/2}dx\\
&\le\int_U|\psi_N'(u_s)|\big(h+C_B^{1/2}|u_s|\big)\,dx\\
&\le L\int_U\psi_N(u_s)\,dx+p\|h\|_{L^p}^p=:Y_s,
\end{align*}
where $L:=p(1+C_B^{1/2})$. Hence, by the Burkholder-Davis-Gundy inequality and Young's inequality, for $t\in[0,T]$,
\begin{align*}
\E\sup_{r\le t}|M^N_r|&\le C_{\mathrm{BDG}}\,\E\bigg[\Big(\sup_{s\le t}Y_s\Big)^{1/2}\Big(\int_0^tY_s\,ds\Big)^{1/2}\bigg]\\
&\le\frac14\E\sup_{s\le t}\int_U\psi_N(u_s)\,dx+C\int_0^t\E\int_U\psi_N(u_s)\,dx\,ds+C,
\end{align*}
where $C$ depends only on $p$, $T$, $C_B$, $\|h\|_{L^p}$ and $C_{\mathrm{BDG}}$. Let
\[\Phi_N(t):=\E\sup_{s\le t}\int_U\psi_N(u_s)\,dx,\qquad t\in[0,T].\]
Note that $\Phi_N(t)<\infty$, as $\psi_N(r)\le\frac12p(p-1)N^{p-2}r^2$ and $\E\sup_{s\le T}\|u_s\|_{L^2}^2<\infty$. Arguing as in the proof of Lemma~\ref{lem:L2}, and using $\int_U\psi_N(u_0)\,dx\le\|u_0\|_{L^p}^p$ by (a), we obtain
\[\frac34\Phi_N(t)\le\E\|u_0\|_{L^p}^p+C\int_0^t\Phi_N(s)\,ds+C,\qquad t\in[0,T],\]
and Gronwall's lemma yields
\begin{multline*}
\E\sup_{t\in[0,T]}\int_U\psi_N(u_t)\,dx+\E\int_0^T\int_U\beta_\delta'(w_t)\psi_N''(w_t)|\nabla w_t|^2\,dx\,dt\\
\le C\big(1+\E\|u_0\|_{L^p}^p\big),
\end{multline*}
with $C$ independent of $N$, $\eps$, $\delta$ and $\lambda$.

\emph{Step 4: $N\to\infty$.} By (a), $\sup_{t\in[0,T]}\int_U\psi_N(u_t)\,dx\uparrow\sup_{t\in[0,T]}\|u_t\|_{L^p}^p$ as $N\uparrow\infty$, and the bound on the first term follows from the monotone convergence theorem. Moreover, $\psi_N''(w_t)=p(p-1)(|w_t|\wedge N)^{p-2}\uparrow p(p-1)|w_t|^{p-2}$, and $|w_t|\ge|\zeta_t|$ by Lemma~\ref{lem:approx-operators} (i). By \eqref{eq:F-grad} and the monotone convergence theorem,
\begin{align*}
m\,\E\int_0^T\int_U|\zeta_t|^{m+p-3}|\nabla\zeta_t|^2\,dx\,dt&\le\E\int_0^T\int_U\beta_\delta'(w_t)|w_t|^{p-2}|\nabla w_t|^2\,dx\,dt\\
&\le C\big(1+\E\|u_0\|_{L^p}^p\big).
\end{align*}
Let $\mu:=\frac{m+p-1}{2}>1$ and $g(r):=r^{[\mu]}$, so that $|g'(\zeta_t)\nabla\zeta_t|^2=\mu^2|\zeta_t|^{m+p-3}|\nabla\zeta_t|^2\in L^1(U)$ for a.e.\ $t\in[0,T]$, $\P$-a.s. For $K\in\N$, let $g_K\in C^1(\R)$ be the odd function that coincides with $g$ on $[0,K]$ and is affine on $[K,\infty)$. As $0\le g_K'\le g'$, the functions $g_K(\zeta_t)\in H^1_0(U)$ satisfy $\nabla g_K(\zeta_t)=g_K'(\zeta_t)\nabla\zeta_t\to g'(\zeta_t)\nabla\zeta_t$ in $L^2(U)$ as $K\to\infty$. By the Poincar\'e inequality, $g_K(\zeta_t)$ converges in $H^1_0(U)$, and its limit is $\zeta_t^{[\mu]}$. Hence $\zeta_t^{[\mu]}\in H^1_0(U)$ with $|\nabla(\zeta_t^{[\mu]})|^2=\mu^2|\zeta_t|^{m+p-3}|\nabla\zeta_t|^2$, which yields the bound on the second term.
\end{proof}

\subsection{Tightness}\label{subsec:tightness}

In this subsection, we combine the a priori estimates with the Stroock-Varopoulos type inequality of Appendix~\ref{app:A}, where the fractional Sobolev spaces are defined. No restriction on $m>1$ and $d\in\N$ is needed here.

\begin{lemma}[Fractional regularity]\label{lem:fractional}
Let $u_0\in L^2(\Omega;L^2(U))$ be $\Fcal_0$-measurable, let Assumption~\ref{ass:noise-L2} hold, and let $\theta\in(0,\frac{2}{m+1})$. Then there exists $C>0$ such that for all $\eps,\delta,\lambda\in(0,1]$,
\[\E\int_0^T\Big(\|\zeta_t\|_{W^{\theta,m+1}}^{m+1}+\|\zeta_t\|_{W^{\theta,2}}^{m+1}\Big)\,dt\le C\big(1+\E\|u_0\|_{L^2}^2\big)\]
and
\[\E\int_0^T\|u_t-\zeta_t\|_{L^2}^2\,dt\le C(\eps+\delta)\big(1+\E\|u_0\|_{L^2}^2\big).\]
\end{lemma}

\begin{proof}
Let $\kappa:=\frac{m+1}{2}>1$, so that $2\kappa=m+1$ and $\theta\in(0,\frac1\kappa)$. By Lemma~\ref{lem:approx-operators} (ii), $\zeta_t^{[\kappa]}\in H^1_0(U)$ for every $t\in[0,T]$. Since $\|\zeta_t^{[\kappa]}\|_{L^2}^2=\int_U|\zeta_t|^{m+1}\,dx$, Lemma~\ref{lem:L2} yields
\[\E\int_0^T\big\|\nabla\big(\zeta_t^{[\kappa]}\big)\big\|_{L^2}^2\,dt+\E\int_0^T\big\|\zeta_t^{[\kappa]}\big\|_{L^2}^2\,dt\le C\big(1+\E\|u_0\|_{L^2}^2\big).\]
In particular, $\zeta^{[\kappa]}\in L^2(0,T;W^{1,2}(U))$ a.s.; here, $t\mapsto\zeta_t^{[\kappa]}$ is strongly measurable in $W^{1,2}(U)$ for the following reason. As $J_{\eps,\delta}=I+\eps A_{\eps,\delta}$ and $j_\delta$ are Lipschitz in $L^2(U)$, $t\mapsto w_t$ and $t\mapsto\zeta_t$ are continuous in $L^2(U)$. Since $|\zeta_t|^m\le\delta^{-1}|w_t|$ by Lemma~\ref{lem:approx-operators} (i), $\{\zeta_t\}_{t\in[0,T]}$ is bounded in $L^{2m}(U)$, and as $2<m+1<2m$, interpolation shows that $t\mapsto\zeta_t$ is continuous in $L^{m+1}(U)$, so that $t\mapsto\zeta_t^{[\kappa]}$ is continuous in $L^2(U)$. Since $W^{1,2}(U)$ embeds continuously and injectively into $L^2(U)$, Borel subsets of $W^{1,2}(U)$ are Borel subsets of $L^2(U)$ by Kuratowski's theorem. Hence $t\mapsto\zeta_t^{[\kappa]}$ is Borel measurable in $W^{1,2}(U)$, and strongly measurable by Pettis' theorem, as $W^{1,2}(U)$ is separable. Moreover, $\|\zeta_t\|_{L^2}^{m+1}\le|U|^{\frac{m-1}{2}}\int_U|\zeta_t|^{m+1}\,dx$ by H\"older's inequality. Hence the first claim follows from Proposition~\ref{runst1} and Corollary~\ref{stroock}, applied for a.e.\ $\omega\in\Omega$ with $\eta=\zeta$, after taking expectations.

Since $u_t-w_t=-\eps A_{\eps,\delta}(u_t)$ and $w_t-\zeta_t=\delta\beta(\zeta_t)$, we have
\[\|u_t-\zeta_t\|_{L^2}^2\le2\eps^2\|A_{\eps,\delta}(u_t)\|_{L^2}^2+2\delta^2\int_U|\zeta_t|^{2m}\,dx,\]
and the second claim follows from Lemma~\ref{lem:L2}.
\end{proof}

Fix an integer $k>2+\frac d2$, let $V:=H^k_0(U)$, and denote by $V^*$ its dual space. Since $C_c^\infty(U)\subset V$ is dense in $H^1_0(U)$, we have continuous and injective embeddings
\[L^2(U)\hookrightarrow H^{-1}(U)\hookrightarrow V^*,\]
where the first embedding is compact, as it is the adjoint of the compact embedding $H^1_0(U)\hookrightarrow L^2(U)$. By the Sobolev embedding $H^{k-2}(\R^d)\hookrightarrow L^\infty(\R^d)$, applied to extensions by zero, there exists $C_V>0$ such that $\|\varphi\|_{L^\infty}+\|\Delta\varphi\|_{L^\infty}\le C_V\|\varphi\|_{H^k_0}$ for every $\varphi\in V$; in particular, $L^1(U)\hookrightarrow V^*$ with $\|v\|_{V^*}\le C_V\|v\|_{L^1}$. For $\alpha\in(0,1]$ and $v\in C([0,T];V^*)$, let
\[\|v\|_{C^\alpha([0,T];V^*)}:=\sup_{t\in[0,T]}\|v(t)\|_{V^*}+\sup_{0\le s<t\le T}\frac{\|v(t)-v(s)\|_{V^*}}{|t-s|^\alpha}.\]

\begin{proposition}[Tightness]\label{prop:tightness}
Let Assumptions~\ref{ass:noise-L2} and~\ref{ass:noise-L6} hold and let $u_0\in L^p(\Omega;L^p(U))$ be $\Fcal_0$-measurable.
\begin{enumerate}[(i)]
\item The family of laws of $u^{\eps,\delta,\lambda}$, $(\eps,\delta,\lambda)\in(0,1]^3$, is tight on $C([0,T];H^{-1}(U))$.
\item Let $(\eps_n,\delta_n,\lambda_n)_{n\in\N}\subset(0,1]^3$ be such that $\eps_n\to0$ and $\delta_n\to0$, and let $u^n:=u^{\eps_n,\delta_n,\lambda_n}$. Then for every $r\in[2,p)$, the laws of $u^n$, $n\in\N$, are tight on $C([0,T];H^{-1}(U))\cap L^r((0,T)\times U)$, equipped with the sum of the norms.
\end{enumerate}
\end{proposition}

\begin{proof}
\emph{Step 1: compact sets in $C([0,T];H^{-1}(U))$.} Let $\alpha:=\frac{1}{m+1}\wedge\frac{p-2}{4p}$ and, for $R>0$,
\[K_R:=\Big\{v\in C([0,T];H^{-1}(U)):\sup_{t\in[0,T]}\|v(t)\|_{L^2}\le R,\ \|v\|_{C^\alpha([0,T];V^*)}\le R\Big\}.\]
We show that $K_R$ is compact in $C([0,T];H^{-1}(U))$. For every $t\in[0,T]$, the set $\{v(t):v\in K_R\}$ is bounded in $L^2(U)$, hence relatively compact in $H^{-1}(U)$. By Ehrling's lemma, for every $\nu>0$ there exists $C_\nu>0$ such that $\|v\|_{-1}\le\nu\|v\|_{L^2}+C_\nu\|v\|_{V^*}$ for every $v\in L^2(U)$, so that
\[\|v(t)-v(s)\|_{-1}\le2\nu R+C_\nu R|t-s|^\alpha,\qquad v\in K_R,\ s,t\in[0,T].\]
Hence $K_R$ is equicontinuous in $C([0,T];H^{-1}(U))$, and relatively compact by the Arzel\`a-Ascoli theorem. Moreover, $K_R$ is closed: if $v_j\in K_R$ converge to $v$ in $C([0,T];H^{-1}(U))$, then $\|v(t)\|_{L^2}\le\liminf_j\|v_j(t)\|_{L^2}\le R$ for every $t$, as bounded sequences in $L^2(U)$ have weakly convergent subsequences, and $\|v\|_{C^\alpha([0,T];V^*)}\le R$, as $v_j(t)\to v(t)$ in $V^*$ for every $t$.

\emph{Step 2: proof of (i).} Let $(\eps,\delta,\lambda)\in(0,1]^3$ and $u=u^{\eps,\delta,\lambda}$. Then, a.s., $u$ has continuous paths in $L^2(U)$, hence in $H^{-1}(U)$, and $u_t=u_0+D_t+I_t$, where
\[D_t:=\int_0^t b_s\,ds,\quad b_s:=A_{\eps,\delta}(u_s)+F_\lambda(u_s),\qquad I_t:=\int_0^tB(u_s)\,dW_s.\]
For $\varphi\in V$, Lemma~\ref{lem:approx-operators} (ii) and integration by parts yield
\[\<A_{\eps,\delta}(u_s),\varphi\>=-\int_U\nabla\Psi_{\eps,\delta}(w_s)\cdot\nabla\varphi\,dx=\int_U\Psi_{\eps,\delta}(w_s)\Delta\varphi\,dx.\]
As $\Psi_{\eps,\delta}(w_s)=\beta(\zeta_s)+\eps w_s$, it follows that $\|A_{\eps,\delta}(u_s)\|_{V^*}\le C_V(\|\zeta_s\|_{L^m}^m+\eps\|w_s\|_{L^1})$. Moreover, $\|F_\lambda(u_s)\|_{V^*}\le C_V\|F_\lambda(u_s)\|_{L^1}\le2^\ell C_VC_F(|U|+\|u_s\|_{L^\ell}^\ell)$ by Lemma~\ref{lem:approx-operators} (i). As $2\ell\le p$, by H\"older's inequality, we get $\|b_s\|_{V^*}\le g_s$ with
\[g_s:=C\big(1+\|\zeta_s\|_{L^{m+1}}^m+\eps\|w_s\|_{L^2}+\|u_s\|_{L^p}^{\frac p2}\big),\]
where $C$ depends only on $C_V$, $C_F$, $\ell$, $m$, $p$ and $U$. Since $\frac{m+1}{m}\in(1,2)$, we have $y^{\frac{m+1}{m}}\le1+y^2$ for $y\ge0$, and as $\eps\le1$, it follows that
\[g_s^{\frac{m+1}{m}}\le C\Big(1+\int_U|\zeta_s|^{m+1}\,dx+\eps\cdot\eps\|w_s\|_{L^2}^2+\|u_s\|_{L^p}^p\Big),\]
so that $\E\int_0^Tg_s^{\frac{m+1}{m}}\,ds\le C(1+\E\|u_0\|_{L^p}^p)$ by Lemmas~\ref{lem:L2} and~\ref{lem:Lq}. By H\"older's inequality with exponents $m+1$ and $\frac{m+1}{m}$,
\[\|D_t-D_s\|_{V^*}\le\int_s^tg_r\,dr\le|t-s|^{\frac{1}{m+1}}\|g\|_{L^{\frac{m+1}{m}}(0,T)},\qquad0\le s\le t\le T.\]
By the Burkholder-Davis-Gundy inequality for Hilbert space valued stochastic integrals, see \cite{DPZ:14}, Assumption~\ref{ass:noise-L2} and Lemma~\ref{lem:Lq}, for $0\le s\le t\le T$,
\begin{align*}
\E\|I_t-I_s\|_{L^2}^p&\le C\,\E\Big(\int_s^t\|B(u_r)\|_{L_2(S,L^2)}^2\,dr\Big)^{\frac p2}\le C|t-s|^{\frac p2}\Big(1+\E\sup_{r\in[0,T]}\|u_r\|_{L^2}^p\Big)\\
&\le C|t-s|^{\frac p2}\big(1+\E\|u_0\|_{L^p}^p\big).
\end{align*}
Since $I$ has continuous paths in $L^2(U)$, $\frac p2>1$ and $0<\frac{p-2}{4p}<\frac1p(\frac p2-1)$, Kolmogorov's continuity theorem, see \cite[Theorem I.2.1]{RY:99}, yields
\[\E\bigg(\sup_{0\le s<t\le T}\frac{\|I_t-I_s\|_{L^2}}{|t-s|^{(p-2)/(4p)}}\bigg)^p\le C\big(1+\E\|u_0\|_{L^p}^p\big).\]
Here, we have used that the proof of \cite[Theorem I.2.1]{RY:99} bounds the left-hand side by the constant of the preceding moment estimate times a constant that depends only on $T$ and the exponents. Since $\|\cdot\|_{V^*}\le C\|\cdot\|_{L^2}$ and $\alpha=\frac{1}{m+1}\wedge\frac{p-2}{4p}$, we obtain
\[\|u\|_{C^\alpha([0,T];V^*)}\le C\bigg(\sup_{t\in[0,T]}\|u_t\|_{L^2}+\|g\|_{L^{\frac{m+1}{m}}(0,T)}+\sup_{0\le s<t\le T}\frac{\|I_t-I_s\|_{L^2}}{|t-s|^{(p-2)/(4p)}}\bigg),\]
where $C$ depends only on $T$, $C_V$, $m$, $p$ and $U$. By Chebyshev's inequality, Lemma~\ref{lem:L2}, the bound on $\E\int_0^Tg_s^{\frac{m+1}{m}}\,ds$ and the Kolmogorov bound above, it follows that
\begin{align*}
\sup_{(\eps,\delta,\lambda)\in(0,1]^3}\P\big(u^{\eps,\delta,\lambda}\notin K_R\big)&\le C\big(R^{-2}+R^{-\frac{m+1}{m}}+R^{-p}\big)\big(1+\E\|u_0\|_{L^p}^p\big)\\
&\to0\quad\text{as }R\to\infty,
\end{align*}
which, together with Step 1, proves (i).

\emph{Step 3: tightness in $L^2((0,T)\times U)$.} We use the following criterion: a family of Borel probability measures $\{\mu_i\}$ on a complete separable metric space $E$ is tight, provided that for all $\eta,\xi>0$, there exist finitely many balls of radius $\xi$ whose union $K$ satisfies $\mu_i(K)\ge1-\eta$ for all $i$. Indeed, given $\eta>0$, we may choose such unions $K^{(l)}$ of finitely many closed balls for $\eta2^{-l}$ and $\xi=\frac1l$, $l\in\N$. Then $\bigcap_{l}K^{(l)}$ is closed and totally bounded, hence compact, and its complement has $\mu_i$-measure at most $\eta$ for all $i$.

Fix $\theta\in(0,\frac{2}{m+1})$ and let $\zeta^n$ be defined as $\zeta$, with $(\eps,\delta,\lambda)=(\eps_n,\delta_n,\lambda_n)$. By Lemma~\ref{lem:fractional} and H\"older's inequality in time, $\E\|\zeta^n\|_{L^2(0,T;W^{\theta,2})}^{m+1}\le C$ for all $n$. By fact (ii) in Appendix~\ref{app:A} and Ehrling's lemma, for every $\nu>0$ there exists $C_\nu>0$ such that $\|v\|_{L^2}\le\nu\|v\|_{W^{\theta,2}}+C_\nu\|v\|_{-1}$ for every $v\in W^{\theta,2}(U)$; integrating in time, we get, for every $z\in L^2(0,T;W^{\theta,2}(U))$,
\begin{equation}\label{eq:ehrling-time}
\|z\|_{L^2(0,T;L^2)}\le\nu\|z\|_{L^2(0,T;W^{\theta,2})}+C_\nu\|z\|_{L^2(0,T;H^{-1})}.
\end{equation}

Let $\eta,\xi>0$. By Steps 1 and 2 and Chebyshev's inequality, there exists $R\ge1$ such that
\[\P(u^n\notin K_R)+\P\big(\|\zeta^n\|_{L^2(0,T;W^{\theta,2})}>R\big)\le\frac\eta2\quad\text{for all }n\in\N.\]
Let $\nu:=\frac{\xi}{8R}$ and $\rho:=\frac\xi2\wedge\frac{\xi}{8C_\nu(1+C_U)}$. As $K_R$ is compact in $C([0,T];H^{-1}(U))$, and hence in $L^2(0,T;H^{-1}(U))$, there exist $v_1,\dots,v_N\in K_R$ such that every $v\in K_R$ satisfies $\|v-v_i\|_{L^2(0,T;H^{-1})}\le\rho$ for some $i$. For $i=1,\dots,N$, let $K_{R,i}$ be the set of all $z\in L^2(0,T;W^{\theta,2}(U))$ such that
\[\|z\|_{L^2(0,T;W^{\theta,2})}\le R\quad\text{and}\quad\|z-v_i\|_{L^2(0,T;H^{-1})}\le(1+C_U)\rho.\]
By \eqref{eq:ehrling-time}, $\|z-z'\|_{L^2(0,T;L^2)}\le2\nu R+2C_\nu(1+C_U)\rho\le\frac\xi2$ for all $z,z'\in K_{R,i}$. Choose $z_i\in K_{R,i}$ if $K_{R,i}\neq\emptyset$. By Lemma~\ref{lem:fractional}, $\E\|u^n-\zeta^n\|_{L^2(0,T;L^2)}^2\le C(\eps_n+\delta_n)\to0$, so that there exists $n_0\in\N$ such that $\P(\|u^n-\zeta^n\|_{L^2(0,T;L^2)}>\rho)\le\frac\eta2$ for all $n\ge n_0$. Let $n\ge n_0$ and consider the event where $u^n\in K_R$, $\|\zeta^n\|_{L^2(0,T;W^{\theta,2})}\le R$ and $\|u^n-\zeta^n\|_{L^2(0,T;L^2)}\le\rho$, which has probability at least $1-\eta$. On this event, there exists $i$ with $\|u^n-v_i\|_{L^2(0,T;H^{-1})}\le\rho$, so that $\|\zeta^n-v_i\|_{L^2(0,T;H^{-1})}\le(1+C_U)\rho$, using $\|\cdot\|_{-1}\le C_U\|\cdot\|_{L^2}$. Hence $\zeta^n\in K_{R,i}$, and
\[\|u^n-z_i\|_{L^2(0,T;L^2)}\le\|u^n-\zeta^n\|_{L^2(0,T;L^2)}+\|\zeta^n-z_i\|_{L^2(0,T;L^2)}\le\rho+\frac\xi2\le\xi.\]
Since each of the finitely many laws of $u^1,\dots,u^{n_0-1}$ is tight on $L^2((0,T)\times U)$, the case $n<n_0$ is covered by finitely many further balls of radius $\xi$. By the criterion above, the laws of $u^n$, $n\in\N$, are tight on $L^2((0,T)\times U)$.

\emph{Step 4: proof of (ii).} Let $r\in[2,p)$ and $\sigma\in(0,1]$ with $\frac1r=\frac\sigma2+\frac{1-\sigma}{p}$. Let $\eta>0$. By Step 3, Step 2 and Lemma~\ref{lem:Lq}, there exist a compact set $K'\subset L^2((0,T)\times U)$ and $R>0$ such that
\[\P(u^n\notin K')+\P(u^n\notin K_R)+\P\big(\|u^n\|_{L^p((0,T)\times U)}>R\big)\le\eta\quad\text{for all }n\in\N.\]
Let $K'':=\{v\in K'\cap K_R:\|v\|_{L^p((0,T)\times U)}\le R\}$. If $(v_j)\subset K''$, then a subsequence converges in $L^2((0,T)\times U)$ and in $C([0,T];H^{-1}(U))$, and the limits coincide, as both convergences imply convergence in $L^2(0,T;H^{-1}(U))$. The limit $v$ belongs to $K''$, since $K'$, $K_R$ and, by Fatou's lemma, the ball $\{\|\cdot\|_{L^p((0,T)\times U)}\le R\}$ are closed with respect to these convergences. By interpolation, $\|v_j-v\|_{L^r((0,T)\times U)}\le(2R)^{1-\sigma}\|v_j-v\|_{L^2((0,T)\times U)}^\sigma\to0$ along this subsequence. Hence $K''$ is compact in $C([0,T];H^{-1}(U))\cap L^r((0,T)\times U)$, and $\P(u^n\notin K'')\le\eta$ for all $n$, which proves (ii).
\end{proof}

\begin{remark}[Order of the limits]\label{rem:order}
Since the estimates in Lemmas~\ref{lem:L2}--\ref{lem:fractional} are uniform in $(\eps,\delta,\lambda)\in(0,1]^3$, we let all three parameters tend to zero simultaneously along a single sequence $(\eps_n,\delta_n,\lambda_n)\to0$. In particular, no iterated passage to the limit is needed, so that no intermediate limit equations have to be solved. The three parameters play different roles. By Lemma~\ref{lem:fractional}, $\eps$ and $\delta$ control the distance between $u$ and $\zeta$, and the spatial regularity obtained from the Stroock-Varopoulos type inequality holds for $\zeta$, so that $\eps_n\to0$ and $\delta_n\to0$ are used in the proof of Proposition~\ref{prop:tightness} (ii). The parameter $\lambda$ enters the proof of tightness only through the bounds on $F_\lambda$ in Lemma~\ref{lem:approx-operators} (i), which are uniform in $\lambda$; the assumption $\lambda_n\to0$ is needed only in Proposition~\ref{prop:limit}, for the identification of the nonlinearity $F$ in the limit, where $F_{\lambda_n}(u^n)\to F(u)$ requires $\lambda_n\to0$.
\end{remark}

\subsection{Passage to the limit}\label{subsec:limit}

Let $\{e_k\}_{k\in\N}$ be the orthonormal basis of $S$ from Assumption~\ref{ass:noise-L6}, and let $S_1$ be the completion of $S$ with respect to the norm $\|s\|_{S_1}^2:=\sum_{k\in\N}k^{-2}(s,e_k)_S^2$. Then the embedding $S\hookrightarrow S_1$ is Hilbert-Schmidt, and $W$ has a version with continuous paths in $S_1$, which we fix; moreover, $\beta_k(t):=k^2(W_t,e_k)_{S_1}$, $k\in\N$, are independent standard Brownian motions with $W=\sum_{k\in\N}e_k\beta_k$, see \cite{DPZ:14}. Recall that a process $\tilde W$ with continuous paths in $S_1$ is a cylindrical Wiener process in $S$ with respect to a filtration $\{\Gcal_t\}$ if $\tilde W$ is $\{\Gcal_t\}$-adapted, $\tilde W_t-\tilde W_s$ is independent of $\Gcal_s$ for $0\le s\le t$, and $\tilde W$ has the same law as $W$ on $C([0,T];S_1)$.

\begin{proposition}[Passage to the limit]\label{prop:limit}
Let Assumptions~\ref{ass:noise-L2} and~\ref{ass:noise-L6} hold, let $u_0\in L^p(\Omega;L^p(U))$ be $\Fcal_0$-measurable, let $(\eps_n,\delta_n,\lambda_n)_{n\in\N}\subset(0,1]^3$ with $(\eps_n,\delta_n,\lambda_n)\to0$, let $u^n:=u^{\eps_n,\delta_n,\lambda_n}$, let $\zeta^n$ be defined as $\zeta$, with $(\eps,\delta,\lambda)=(\eps_n,\delta_n,\lambda_n)$, and let $\kappa:=\frac{m+1}{2}$. Let $\Zcal:=C([0,T];H^{-1}(U))\cap L^2((0,T)\times U)$, equipped with the sum of the norms. Then there exist a complete probability space $(\tilde\Omega,\tilde\Fcal,\tilde\P)$, a subsequence of $(u^n)$, which we do not relabel, and random variables $\tilde u^n,\tilde u$ with values in $\Zcal$, $\tilde W^n,\tilde W$ with values in $C([0,T];S_1)$, and $\tilde Z^n,\tilde Z$ with values in $L^2(0,T;H^1_0(U))$, $n\in\N$, such that the following hold.
\begin{enumerate}[(a)]
\item For every $n\in\N$, the random variable $(\tilde u^n,\tilde W^n,\tilde Z^n)$ has the same law as $(u^n,W,(\zeta^n)^{[\kappa]})$ on
\[\Zcal\times C([0,T];S_1)\times L^2(0,T;H^1_0(U)).\]
\item $\tilde\P$-a.s., $\tilde u^n\to\tilde u$ in $\Zcal$, $\tilde W^n\to\tilde W$ in $C([0,T];S_1)$, and $\tilde Z^n\rightharpoonup\tilde Z$ weakly in $L^2(0,T;H^1_0(U))$.
\item Let $\{\tilde\Fcal_t\}_{t\in[0,T]}$ be the smallest filtration satisfying the usual conditions such that $\tilde u$ and $\tilde W$ are adapted. Then $(\tilde\Omega,\tilde\Fcal,\{\tilde\Fcal_t\}_{t\in[0,T]},\tilde\P,\tilde W,\tilde u)$ is a martingale solution to \eqref{eq:main} on $[0,T]$ with initial distribution the law of $u_0$. Moreover, $\tilde Z=\tilde u^{[\kappa]}$, and, with a constant $C>0$ that does not depend on $u_0$,
\[\tilde\E\sup_{t\in[0,T]}\|\tilde u_t\|_{L^p}^p+\tilde\E\int_0^T\big\|\nabla\big(\tilde u_t^{[\kappa]}\big)\big\|_{L^2}^2\,dt+\tilde\E\int_0^T\int_U|\tilde u_t|^{m+1}\,dx\,dt\le C\big(1+\E\|u_0\|_{L^p}^p\big).\]
\end{enumerate}
\end{proposition}

\begin{proof}
\emph{Step 1: Skorokhod-Jakubowski representation.} Let $L^2_w(0,T;H^1_0(U))$ denote $L^2(0,T;H^1_0(U))$ with the weak topology, and let $\Xcal:=\Zcal\times C([0,T];S_1)\times L^2_w(0,T;H^1_0(U))$. Since $\Zcal$ and $C([0,T];S_1)$ are separable Banach spaces and $L^2(0,T;H^1_0(U))$ is a separable Hilbert space, there exists a countable family of continuous real functions on $\Xcal$ which separates its points; moreover, the Borel $\sigma$-algebras of $L^2(0,T;H^1_0(U))$ with respect to the weak and the norm topology coincide. The laws of $u^n$ are tight on $\Zcal$ by Proposition~\ref{prop:tightness} (ii) with $r=2$, and the law of $W$ is tight on the Polish space $C([0,T];S_1)$. As closed balls in $L^2(0,T;H^1_0(U))$ are weakly compact, and
\[\E\big\|(\zeta^n)^{[\kappa]}\big\|_{L^2(0,T;H^1_0)}^2=\E\int_0^T\big\|\nabla\big((\zeta^n_t)^{[\kappa]}\big)\big\|_{L^2}^2\,dt\le C\]
by Lemma~\ref{lem:L2}, the laws of $(\zeta^n)^{[\kappa]}$ are tight on $L^2_w(0,T;H^1_0(U))$. Hence the laws of $(u^n,W,(\zeta^n)^{[\kappa]})$, $n\in\N$, are tight on $\Xcal$, and the Skorokhod-Jakubowski theorem, see \cite[Theorem 2]{J:97}, yields a probability space $(\tilde\Omega,\tilde\Fcal,\tilde\P)$, a subsequence and random variables satisfying (a) and (b); replacing $\tilde\Fcal$ by its $\tilde\P$-completion, we may assume that $(\tilde\Omega,\tilde\Fcal,\tilde\P)$ is complete.

\emph{Step 2: the approximating equations on $\tilde\Omega$.} Fix $n\in\N$ and let
\[b_n(v):=A_{\eps_n,\delta_n}(v)+F_{\lambda_n}(v),\qquad v\in L^2(U).\] Since $C([0,T];L^2(U))$ is the image of a Polish space under a continuous injective map into $\Zcal$, it is a Borel subset of $\Zcal$ by Kuratowski's theorem, and (a) implies that $\tilde u^n\in C([0,T];L^2(U))$, $\tilde\P$-a.s. Let $\tilde w^n_t:=J_{\eps_n,\delta_n}(\tilde u^n_t)$ and $\tilde\zeta^n_t:=j_{\delta_n}(\tilde w^n_t)$. Since $w^n$, $\zeta^n$ and $(\zeta^n)^{[\kappa]}$ are Borel functions of $u^n$, (a) implies that $\tilde Z^n=(\tilde\zeta^n)^{[\kappa]}$, $\tilde\P$-a.s., and that the bounds of Lemmas~\ref{lem:L2}--\ref{lem:fractional} hold for $\tilde u^n$, $\tilde w^n$ and $\tilde\zeta^n$ with the same constants.

Let $\{\tilde\Fcal^n_t\}$ be the smallest filtration satisfying the usual conditions such that $\tilde u^n$ and $\tilde W^n$ are adapted. Since $u^n$ is $\{\Fcal_t\}$-adapted, $W_t-W_s$ is independent of $\sigma(u^n_r,W_r:r\le s)$ for $0\le s\le t\le T$. As this property only depends on the joint law of $(u^n,W)$, (a) implies that $\tilde W^n_t-\tilde W^n_s$ is independent of $\sigma(\tilde u^n_r,\tilde W^n_r:r\le s)$, and hence, by the continuity of paths, of $\tilde\Fcal^n_s$. Thus $\tilde W^n$ is a cylindrical Wiener process in $S$ with respect to $\{\tilde\Fcal^n_t\}$.

We show that, $\tilde\P$-a.s.,
\begin{equation}\label{eq:approx-tilde}
\tilde u^n_t=\tilde u^n_0+\int_0^tb_n(\tilde u^n_s)\,ds+\int_0^tB(\tilde u^n_s)\,d\tilde W^n_s\quad\text{for all }t\in[0,T].
\end{equation}
For $v\in C([0,T];L^2(U))$, $y\in C([0,T];S_1)$, $N\in\N$ and $\varrho>0$, let $\beta_k^y(t):=k^2(y_t,e_k)_{S_1}$, $R(v)_t:=v_t-v_0-\int_0^tb_n(v_s)\,ds$ and
\[\Gamma^{N,\varrho}(v,y)_t:=\sum_{k=1}^N\sum_{i\ge0}B(v_{i\varrho\wedge t})e_k\big(\beta_k^y((i+1)\varrho\wedge t)-\beta_k^y(i\varrho\wedge t)\big).\]
Both $\Gamma^{N,\varrho}$ and $R$ are continuous maps with values in $C([0,T];L^2(U))$. Since $s\mapsto B(u^n_s)e_k$ is continuous and adapted, and $\E\int_0^T\sum_{k\in\N}\|B(u^n_s)e_k\|_{L^2}^2\,ds<\infty$, Doob's inequality and dominated convergence yield that $\Gamma^{N,\varrho}(u^n,W)\to\int_0^\cdot B(u^n_s)\,dW_s$ in probability in $C([0,T];L^2(U))$, as first $\varrho\to0$ and then $N\to\infty$. As $R(u^n)=\int_0^\cdot B(u^n_s)\,dW_s$ by \eqref{eq:approx}, we get
\[\lim_{N\to\infty}\lim_{\varrho\to0}\E\Big[\big\|R(u^n)-\Gamma^{N,\varrho}(u^n,W)\big\|_{C([0,T];L^2)}\wedge1\Big]=0.\]
By (a), the same holds with $(u^n,W)$ replaced by $(\tilde u^n,\tilde W^n)$. On the other hand, as $\tilde W^n$ is a cylindrical Wiener process with respect to $\{\tilde\Fcal^n_t\}$, $\beta_k^{\tilde W^n}$, $k\in\N$, are independent $\{\tilde\Fcal^n_t\}$-Brownian motions, and the same argument shows that $\Gamma^{N,\varrho}(\tilde u^n,\tilde W^n)\to\int_0^\cdot B(\tilde u^n_s)\,d\tilde W^n_s$ in probability in $C([0,T];L^2(U))$. Hence $R(\tilde u^n)=\int_0^\cdot B(\tilde u^n_s)\,d\tilde W^n_s$, which is \eqref{eq:approx-tilde}.

\emph{Step 3: convergence of the nonlinear terms.} By (b), $\tilde u^n\to\tilde u$ in $L^2((0,T)\times U)$, $\tilde\P$-a.s., and by Step 2 and Lemma~\ref{lem:fractional}, $\tilde\E\|\tilde u^n-\tilde\zeta^n\|_{L^2((0,T)\times U)}^2\le C(\eps_n+\delta_n)\to0$. Hence $\tilde u^n\to\tilde u$ and $\tilde\zeta^n\to\tilde u$ in measure with respect to $\tilde\P\otimes dt\otimes dx$ on $\tilde\Omega\times(0,T)\times U$, and, after passing to a subsequence, also $\tilde\P\otimes dt\otimes dx$-a.e. By Step 2 and Lemmas~\ref{lem:L2} and~\ref{lem:Lq},
\begin{equation}\label{eq:tilde-bounds}\begin{split}
&\tilde\E\sup_{t\in[0,T]}\|\tilde u^n_t\|_{L^p}^p+\tilde\E\int_0^T\int_U|\tilde\zeta^n_t|^{m+1}\,dx\,dt\\
&\quad+\tilde\E\|\tilde Z^n\|_{L^2(0,T;H^1_0)}^2+\eps_n\tilde\E\int_0^T\|\tilde w^n_t\|_{L^2}^2\,dt\le C.
\end{split}\end{equation}
\begin{enumerate}[(i)]
\item Since $|\beta(\tilde\zeta^n)|^{\frac{m+1}{m}}=|\tilde\zeta^n|^{m+1}$, the sequence $\beta(\tilde\zeta^n)$ is uniformly integrable on $\tilde\Omega\times(0,T)\times U$ by \eqref{eq:tilde-bounds}, and Vitali's theorem yields $\beta(\tilde\zeta^n)\to\tilde u^{[m]}$ in $L^1(\tilde\Omega\times(0,T)\times U)$.
\item By Lemma~\ref{lem:approx-operators} (i), $F_{\lambda_n}(\tilde u^n)\to F(\tilde u)$ a.e. Since $|F_{\lambda_n}(\tilde u^n)|\le2^\ell C_F(1+|\tilde u^n|^\ell)$ is bounded in $L^2(\tilde\Omega\times(0,T)\times U)$ by \eqref{eq:tilde-bounds} and $2\ell\le p$, Vitali's theorem yields $F_{\lambda_n}(\tilde u^n)\to F(\tilde u)$ in $L^1(\tilde\Omega\times(0,T)\times U)$.
\item By \eqref{eq:tilde-bounds}, $\tilde\E\int_0^T\eps_n\|\tilde w^n_t\|_{L^1}\,dt\le(T|U|\eps_n)^{1/2}\big(\eps_n\tilde\E\int_0^T\|\tilde w^n_t\|_{L^2}^2\,dt\big)^{1/2}\to0$.
\item By (b) and Fatou's lemma, since $v\mapsto\sup_{t\in[0,T]}\|v(t)\|_{L^p}$ is lower semicontinuous on $C([0,T];H^{-1}(U))$, we have $\tilde\E\sup_{t\in[0,T]}\|\tilde u_t\|_{L^p}^p\le C$; in particular, $\tilde u_t\in L^p(U)$ for all $t\in[0,T]$, $\tilde\P$-a.s. By Fatou's lemma, $\tilde\E\int_0^T\int_U|\tilde u_t|^{m+1}\,dx\,dt\le C$. Moreover, $B(\tilde u^n)\to B(\tilde u)$ in $L^2(0,T;L_2(S,L^2(U)))$, $\tilde\P$-a.s., by Assumption~\ref{ass:noise-L2} (ii).
\item We have $\tilde Z^n=(\tilde\zeta^n)^{[\kappa]}\to\tilde u^{[\kappa]}$ a.e., and since $|\tilde Z^n|^2=|\tilde\zeta^n|^{m+1}$, this convergence also holds in $L^1(\tilde\Omega\times(0,T)\times U)$ by Vitali's theorem and \eqref{eq:tilde-bounds}. On the other hand, for $\xi\in L^\infty(\tilde\Omega)$ and $g\in L^\infty((0,T)\times U)$, (b) yields $\xi\int_0^T\int_U\tilde Z^n g\,dx\,dt\to\xi\int_0^T\int_U\tilde Z g\,dx\,dt$, $\tilde\P$-a.s., and these random variables are uniformly integrable by \eqref{eq:tilde-bounds}. Hence $\tilde\E[\xi\int_0^T\int_U(\tilde Z-\tilde u^{[\kappa]})g\,dx\,dt]=0$ for all such $\xi$ and $g$, that is, $\tilde Z=\tilde u^{[\kappa]}$. By the weak lower semicontinuity of the norm and Fatou's lemma, $\tilde\E\int_0^T\|\nabla(\tilde u_t^{[\kappa]})\|_{L^2}^2\,dt\le\liminf_n\tilde\E\|\tilde Z^n\|_{L^2(0,T;H^1_0)}^2\le C$.
\end{enumerate}

\emph{Step 4: the limit filtration.} As an a.s.\ limit of $\tilde W^n$, $\tilde W$ has the same law as $W$ on $C([0,T];S_1)$. Let $0\le r_1<\dots<r_j\le s\le t\le T$, $\chi\in C_b((H^{-1}(U))^j\times S_1^j)$ and $g\in C_b(S_1)$. By Step 2,
\begin{align*}
&\tilde\E\big[\chi(\tilde u^n_{r_1},\dots,\tilde u^n_{r_j},\tilde W^n_{r_1},\dots,\tilde W^n_{r_j})\,g(\tilde W^n_t-\tilde W^n_s)\big]\\
&=\tilde\E\big[\chi(\tilde u^n_{r_1},\dots,\tilde u^n_{r_j},\tilde W^n_{r_1},\dots,\tilde W^n_{r_j})\big]\,\tilde\E\big[g(\tilde W^n_t-\tilde W^n_s)\big],
\end{align*}
and letting $n\to\infty$, by (b) and dominated convergence, the same identity holds for $\tilde u$ and $\tilde W$. Hence $\tilde W_t-\tilde W_s$ is independent of $\sigma(\tilde u_r,\tilde W_r:r\le s)$, and, by the continuity of paths, of $\tilde\Fcal_s$. Thus $\tilde W$ is a cylindrical Wiener process in $S$ with respect to $\{\tilde\Fcal_t\}$. Moreover, $\tilde u$ is $\{\tilde\Fcal_t\}$-adapted with continuous paths in $H^{-1}(U)$, and hence predictable as an $H^{-1}(U)$-valued process. By Step 3 (iv), $\tilde u_t\in L^p(U)$ for all $t\in[0,T]$, $\tilde\P$-a.s., and since Borel subsets of $L^2(U)$ are Borel subsets of $H^{-1}(U)$ by Kuratowski's theorem, $\tilde u$ is, after a modification on a $\tilde\P$-null set, also predictable as an $L^2(U)$-valued process. Hence, by Assumption~\ref{ass:noise-L2} and Step 3 (iv), $B(\tilde u)$ is an $\{\tilde\Fcal_t\}$-predictable process with values in $L_2(S,L^2(U))$ and $\tilde\E\int_0^T\|B(\tilde u_t)\|_{L_2(S,L^2)}^2\,dt<\infty$. Similarly, by Step 2, $B(\tilde u^n)$ is an $\{\tilde\Fcal^n_t\}$-predictable process for every $n\in\N$.

\emph{Step 5: passage to the limit in the equation.} Fix $\varphi\in\Tcal$, so that $\varphi\in L^\infty(U)$ and $\Delta\varphi\in L^\infty(U)$. Since $\Psi_{\eps_n,\delta_n}(\tilde w^n_s)\in H^1_0(U)$ by Lemma~\ref{lem:approx-operators} (ii), integrating by parts twice yields $\<A_{\eps_n,\delta_n}(\tilde u^n_s),\varphi\>=\int_U(\beta(\tilde\zeta^n_s)+\eps_n\tilde w^n_s)\Delta\varphi\,dx$. Hence, by \eqref{eq:approx-tilde}, $\tilde\P$-a.s., for all $t\in[0,T]$,
\begin{align*}
\int_U\tilde u^n_t\varphi\,dx&=\int_U\tilde u^n_0\varphi\,dx+\int_0^t\int_U\big(\beta(\tilde\zeta^n_s)+\eps_n\tilde w^n_s\big)\Delta\varphi\,dx\,ds\\
&\quad+\int_0^t\int_UF_{\lambda_n}(\tilde u^n_s)\varphi\,dx\,ds+\int_0^t\big(\varphi,B(\tilde u^n_s)\,d\tilde W^n_s\big)_{L^2}.
\end{align*}
By (b), $\tilde\P$-a.s., the left-hand side converges to $\<\tilde u_t,\varphi\>$ uniformly in $t\in[0,T]$, and the first term on the right-hand side converges to $\<\tilde u_0,\varphi\>$. By Step 3 (i)--(iii), the Lebesgue integrals on the right-hand side converge in $L^1(\tilde\Omega)$, uniformly in $t\in[0,T]$, to the corresponding integrals with $\beta(\tilde\zeta^n)+\eps_n\tilde w^n$ replaced by $\tilde u^{[m]}$ and $F_{\lambda_n}(\tilde u^n)$ replaced by $F(\tilde u)$. By Step 3 (iv), Step 4 and \cite[Lemma 2.1]{DGHT:11}, $\int_0^\cdot B(\tilde u^n_s)\,d\tilde W^n_s\to\int_0^\cdot B(\tilde u_s)\,d\tilde W_s$ in probability in $L^2(0,T;L^2(U))$. Passing to a subsequence, we conclude that, $\tilde\P$-a.s., the identity in Definition~\ref{def:martingale-solution} (iii) holds for a.e.\ $t\in[0,T]$, and hence for all $t\in[0,T]$, as both sides are continuous in $t$.

Finally, $\tilde u^n_0$ has the same law as $u_0$ for every $n$, and $\tilde u^n_0\to\tilde u_0$ in $H^{-1}(U)$, $\tilde\P$-a.s., so that $\tilde u_0$ has the same law as $u_0$. Together with Steps 3 and 4, this shows that $(\tilde\Omega,\tilde\Fcal,\{\tilde\Fcal_t\},\tilde\P,\tilde W,\tilde u)$ is a martingale solution to \eqref{eq:main} on $[0,T]$ with initial distribution the law of $u_0$, and the remaining claims of (c) follow from Step 3 (iv) and (v).
\end{proof}

\begin{proof}[Proof of Theorem~\ref{thm:main} (i)]
Let $T>0$, and choose any sequence $(\eps_n,\delta_n,\lambda_n)\to0$ in $(0,1]^3$. Then the claim follows from Proposition~\ref{prop:limit}.
\end{proof}

For linear multiplicative noise, or, more generally, if $h=0$ in Assumption~\ref{ass:noise-L6}, nonnegativity is preserved.

\begin{proposition}[Nonnegative solutions]\label{prop:nonnegative}
Let Assumption~\ref{ass:noise-L2} hold, let Assumption~\ref{ass:noise-L6} hold with $h=0$, and let $u_0\in L^p(\Omega;L^p(U))$ be $\Fcal_0$-measurable with $u_0\ge0$ a.e.\ in $U$, $\P$-a.s. Then for all $\eps,\delta,\lambda>0$, $\P$-a.s., $u^{\eps,\delta,\lambda}_t\ge0$ a.e.\ in $U$ for all $t\in[0,T]$. Moreover, the martingale solution $\tilde u$ of Proposition~\ref{prop:limit} satisfies, $\tilde\P$-a.s., $\tilde u_t\ge0$ a.e.\ in $U$ for all $t\in[0,T]$.
\end{proposition}

\begin{proof}
Let $\psi(r):=0$ for $r\ge0$, and let $\psi(r):=\psi_1(r)$ for $r<0$, where $\psi_1$ is the function $\psi_N$ from the proof of Lemma~\ref{lem:Lq} with $3$ and $1$ in place of $p$ and $N$. Then $\psi\in C^2(\R)$ is convex with $\psi''$ bounded and $\psi(0)=\psi'(0)=0$, and by (b) and (c) in the proof of Lemma~\ref{lem:Lq}, $r\psi'(r)\le3\psi(r)$ and $\psi''(r)r^2\le6\psi(r)$ for $r\in\R$. Let $u=u^{\eps,\delta,\lambda}$. It\^o's formula in Step 2 of the proof of Lemma~\ref{lem:Lq} also holds with $\psi_N$ replaced by $\psi$. By Lemma~\ref{lem:approx-operators} (iii), $\int_U\psi'(u_s)A_{\eps,\delta}(u_s)\,dx\le0$; furthermore, $\psi'(u_s)F_\lambda(u_s)\le\gamma\psi'(u_s)u_s\le3\gamma\psi(u_s)$ by Lemma~\ref{lem:approx-operators} (i), and as $h=0$, $\psi''(u_s)\sum_{k\in\N}|B(u_s)e_k|^2\le6C_B\psi(u_s)$. The stochastic integral $\int_0^\cdot(\psi'(u_s),B(u_s)\,dW_s)_{L^2}$ is a martingale, since $\psi'$ is Lipschitz with $\psi'(0)=0$ and $\E\sup_{t\in[0,T]}\|u_t\|_{L^2}^2<\infty$. As $\psi(u_0)=0$, taking expectations yields
\[\E\int_U\psi(u_t)\,dx\le3(\gamma+C_B)\int_0^t\E\int_U\psi(u_s)\,dx\,ds,\qquad t\in[0,T].\]
By Gronwall's lemma, $\E\int_U\psi(u_t)\,dx=0$, that is, $u_t\ge0$ a.e.\ in $U$, $\P$-a.s., for every $t\in[0,T]$, and, by the continuity of $u$ in $L^2(U)$, $\P$-a.s.\ for all $t\in[0,T]$.

The set of all $v\in L^2((0,T)\times U)$ with $v\ge0$ a.e.\ is closed. Hence Proposition~\ref{prop:limit} (a) and (b) imply that $\tilde u\ge0$ a.e.\ in $(0,T)\times U$, $\tilde\P$-a.s. By the continuity of $\tilde u$ in $H^{-1}(U)$, $\tilde\P$-a.s., $\<\tilde u_t,\varphi\>\ge0$ for all $t\in[0,T]$ and all nonnegative $\varphi\in C_c^\infty(U)$, and the claim follows, as $\tilde u_t\in L^p(U)$ for all $t\in[0,T]$, $\tilde\P$-a.s.
\end{proof}

The same argument shows that the strong solution of Theorem~\ref{thm:main} (ii) is nonnegative if $h=0$ and $u_0\ge0$, as it is a limit of approximations $u^{\eps,\delta,\lambda}$ by Corollary~\ref{cor:strong}.

\subsection{Pathwise uniqueness and strong solutions}\label{subsec:uniqueness}

We use the Gelfand triple
\[L^{m+1}(U)\hookrightarrow H^{-1}(U)\equiv\big(H^{-1}(U)\big)^*\hookrightarrow\big(L^{m+1}(U)\big)^*,\]
where $H^{-1}(U)$ is identified with its dual by the Riesz isomorphism with respect to the inner product $(\cdot,\cdot)_{-1}$. Thus, for $g\in H^{-1}(U)$ and $w\in L^{m+1}(U)$, the dual pairing is given by ${}_{(L^{m+1})^*}\<g,w\>_{L^{m+1}}=(g,w)_{-1}$. For $v\in L^{m+1}(U)$, let $A(v)\in(L^{m+1}(U))^*$ be defined by
\[{}_{(L^{m+1})^*}\<A(v),w\>_{L^{m+1}}:=-\int_U v^{[m]}w\,dx,\qquad w\in L^{m+1}(U),\]
so that $\|A(v)\|_{(L^{m+1})^*}\le\|v\|_{L^{m+1}}^m$. We omit the subscripts of this dual pairing if its first entry is $A(v)$ or a difference of such terms.

\begin{lemma}\label{lem:variational}
Let Assumption~\ref{ass:noise-L2} hold and let $(\tilde\Omega,\tilde\Fcal,\{\tilde\Fcal_t\},\tilde\P,\tilde W,\tilde u)$ be a martingale solution to \eqref{eq:main} on $[0,T]$. Then, $\tilde\P$-a.s., $A(\tilde u)\in L^{\frac{m+1}{m}}(0,T;(L^{m+1}(U))^*)$, $F(\tilde u)\in L^\infty(0,T;H^{-1}(U))$, $B(\tilde u)\in L^2(0,T;L_2(S,H^{-1}(U)))$, and
\[\tilde u_t=\tilde u_0+\int_0^tA(\tilde u_s)\,ds+\int_0^tF(\tilde u_s)\,ds+\int_0^tB(\tilde u_s)\,d\tilde W_s\]
in $(L^{m+1}(U))^*$, for all $t\in[0,T]$.
\end{lemma}

\begin{proof}
The integrability claims follow from Definition~\ref{def:martingale-solution} (ii), Assumption~\ref{ass:noise-L2} (i), $\|F(\tilde u)\|_{L^2}\le C(1+\|\tilde u\|_{L^p}^\ell)$, which follows from Assumption~\ref{ass:f}, and the continuous embeddings $L^p(U)\hookrightarrow L^2(U)\hookrightarrow H^{-1}(U)$. Let $w\in L^\infty(U)$ and $\varphi:=(-\Delta)^{-1}w$. Then $\varphi\in\Tcal$, and
\begin{align*}
&(\tilde u_t,w)_{-1}=\<\tilde u_t,\varphi\>,\qquad\<A(\tilde u_s),w\>=\int_U\tilde u_s^{[m]}\Delta\varphi\,dx,\\
&(F(\tilde u_s),w)_{-1}=\int_UF(\tilde u_s)\varphi\,dx,
\end{align*}
and $(\int_0^tB(\tilde u_s)\,d\tilde W_s,w)_{-1}=\int_0^t(\varphi,B(\tilde u_s)\,d\tilde W_s)_{L^2}$. Hence Definition~\ref{def:martingale-solution} (iii) states that, for every fixed $t$, both sides of the claimed identity have the same dual pairing with $w$, $\tilde\P$-a.s. Let $\Wcal\subset L^\infty(U)$ be countable and dense in $L^{m+1}(U)$. Then, $\tilde\P$-a.s., both sides have the same dual pairing with every $w\in\Wcal$ for all rational $t\in[0,T]$. As both sides are continuous in $t\in[0,T]$ with values in $(L^{m+1}(U))^*$ and the dual pairing is continuous in $w\in L^{m+1}(U)$, the identity holds for all $t\in[0,T]$ in $(L^{m+1}(U))^*$.
\end{proof}

\begin{proposition}[Pathwise uniqueness]\label{prop:uniqueness}
Let Assumptions~\ref{ass:noise-L2}, \ref{ass:noise-H-1} and~\ref{ass:f-uniqueness} hold. Let $(\tilde\Omega,\tilde\Fcal,\{\tilde\Fcal_t\},\tilde\P,\tilde W,u)$ and $(\tilde\Omega,\tilde\Fcal,\{\tilde\Fcal_t\},\tilde\P,\tilde W,v)$ be two martingale solutions to \eqref{eq:main} on $[0,T]$, defined on the same filtered probability space with the same cylindrical Wiener process, such that $u_0=v_0$, $\tilde\P$-a.s. Assume in addition that $u$ and $v$ satisfy \eqref{eq:integrability}, $\tilde\P$-a.s. Then, $\tilde\P$-a.s., $u_t=v_t$ for all $t\in[0,T]$.
\end{proposition}

\begin{proof}
\emph{Step 1: It\^o's formula.} Let $\varphi_t:=(-\Delta)^{-1}(u_t-v_t)$. By Lemma~\ref{lem:variational}, $\tilde\P$-a.s., $u-v\in L^{m+1}(0,T;L^{m+1}(U))$ and
\begin{align*}
u_t-v_t&=\int_0^t\big(A(u_s)-A(v_s)\big)\,ds+\int_0^t\big(F(u_s)-F(v_s)\big)\,ds\\
&\quad+\int_0^t\big(B(u_s)-B(v_s)\big)\,d\tilde W_s
\end{align*}
in $(L^{m+1}(U))^*$, for all $t\in[0,T]$. By It\^o's formula for the square of the $H^{-1}(U)$-norm in the above Gelfand triple, see \cite{KR:79} and \cite[Theorem 4.2.5]{LR:15}, applied to the stopped processes $u_{\cdot\wedge\tau_R}-v_{\cdot\wedge\tau_R}$, $R\in\N$, where
\[\tau_R:=\inf\big\{t\in[0,T]:\|u_t\|_{L^p}+\|v_t\|_{L^p}>R\big\}\wedge T,\]
and letting $R\to\infty$, we obtain, $\tilde\P$-a.s., for all $t\in[0,T]$,
\begin{align*}
\|u_t-v_t\|_{-1}^2&=\int_0^t\Big(2\<A(u_s)-A(v_s),u_s-v_s\>+2\big(F(u_s)-F(v_s),u_s-v_s\big)_{-1}\Big)\,ds\\
&\quad+\int_0^t\|B(u_s)-B(v_s)\|_{L_2(S,H^{-1})}^2\,ds+N_t,
\end{align*}
where $N_t:=2\int_0^t\big(u_s-v_s,(B(u_s)-B(v_s))\,d\tilde W_s\big)_{-1}$ is a continuous local martingale with $N_0=0$. Here, the assumptions of \cite[Theorem 4.2.5]{LR:15} hold for the stopped processes, for the following reasons. Setting $\|w\|_{L^p}:=\infty$ for $w\in H^{-1}(U)\setminus L^p(U)$, the map $w\mapsto\|w\|_{L^p}$ is lower semicontinuous on $H^{-1}(U)$, since closed balls of $L^p(U)$ are weakly compact in $L^p(U)$ and hence compact in $H^{-1}(U)$. As $u$ and $v$ are continuous in $H^{-1}(U)$, the function $t\mapsto\|u_t\|_{L^p}+\|v_t\|_{L^p}$ is lower semicontinuous on $[0,T]$, so that $\{t\in[0,T]:\|u_t\|_{L^p}+\|v_t\|_{L^p}>R\}$ is relatively open in $[0,T]$. Hence $\{\tau_R<t\}=\bigcup_{r\in\Q\cap[0,t)}\{\|u_r\|_{L^p}+\|v_r\|_{L^p}>R\}\in\tilde\Fcal_t$, that is, $\tau_R$ is a stopping time. By Definition~\ref{def:martingale-solution} (ii), this open set has Lebesgue measure zero, and is therefore empty, for all sufficiently large $R$, so that $\tau_R=T$ for all sufficiently large $R$, $\tilde\P$-a.s. Moreover, by lower semicontinuity, $\|u_t\|_{L^p}+\|v_t\|_{L^p}\le R$ for $t\le\tau_R$ on $\{\tau_R>0\}$, whereas $u_{\cdot\wedge\tau_R}-v_{\cdot\wedge\tau_R}=u_0-v_0=0$ on $\{\tau_R=0\}$. As $m+1\le2\ell\le p$ and $U$ is bounded, the stopped process is thus bounded in $L^{m+1}(U)$. On $[0,\tau_R]$, its drift is bounded in $(L^{m+1}(U))^*$, since $\|A(w)\|_{(L^{m+1})^*}\le\|w\|_{L^{m+1}}^m$ and $\|F(w)\|_{-1}\le C(1+\|w\|_{L^p}^\ell)$, and its diffusion coefficient is bounded in $L_2(S,H^{-1}(U))$ by Assumption~\ref{ass:noise-H-1}.

\emph{Step 2: estimates.} Let $c_m:=m2^{-m-2}$. By \eqref{eq:weighted-monotonicity},
\begin{align*}
2\<A(u)-A(v),u-v\>&=-2\int_U\big(u^{[m]}-v^{[m]}\big)(u-v)\,dx\\
&\le-2c_m\int_U\big(|u|^{m-1}+|v|^{m-1}\big)(u-v)^2\,dx.
\end{align*}
Moreover,
\[\big(F(u)-F(v),u-v\big)_{-1}=F'(0)\|u-v\|_{-1}^2+\int_U\big(F(u)-F(v)-F'(0)(u-v)\big)\varphi\,dx.\]
Since $(|u|\vee|v|)^{m-1}\le|u|^{m-1}+|v|^{m-1}$, Assumption~\ref{ass:f-uniqueness} and the Cauchy-Schwarz and Young inequalities yield
\begin{align*}
&2\Big|\int_U\big(F(u)-F(v)-F'(0)(u-v)\big)\varphi\,dx\Big|\\
&\le2C_F\Big(\int_U\big(|u|^{m-1}+|v|^{m-1}\big)(u-v)^2\,dx\Big)^{1/2}\Big(\int_U(1+|u|\vee|v|)^{2\ell-m-1}\varphi^2\,dx\Big)^{1/2}\\
&\le c_m\int_U\big(|u|^{m-1}+|v|^{m-1}\big)(u-v)^2\,dx+\frac{C_F^2}{c_m}\int_U(1+|u|\vee|v|)^{2\ell-m-1}\varphi^2\,dx.
\end{align*}
By the Sobolev embedding $H^1_0(U)\hookrightarrow L^{\frac{2(3\vee d)}{(3\vee d)-2}}(U)$, the norm of $\varphi$ in the latter space is bounded by $C\|\nabla\varphi\|_{L^2}=C\|u-v\|_{-1}$. Hence, by H\"older's inequality with exponents $\frac{3\vee d}{2}$ and $\frac{3\vee d}{(3\vee d)-2}$, for a.e.\ $t\in[0,T]$,
\[\int_U(1+|u_t|\vee|v_t|)^{2\ell-m-1}\varphi_t^2\,dx\le g_t\|u_t-v_t\|_{-1}^2,\]
where
\[g_t:=C\Big(\int_U(1+|u_t|\vee|v_t|)^{\frac{3\vee d}{2}(2\ell-m-1)}\,dx\Big)^{\frac{2}{3\vee d}},\qquad\int_0^Tg_t\,dt<\infty\quad\tilde\P\text{-a.s.},\]
by \eqref{eq:integrability}, since $(1+|u|\vee|v|)^{2\ell-m-1}\le C(1+|u|^{2\ell-m-1}+|v|^{2\ell-m-1})$. Finally, by Assumption~\ref{ass:noise-H-1}, there exists $L\ge0$ such that $\|B(u)-B(v)\|_{L_2(S,H^{-1})}^2\le L\|u-v\|_{-1}^2$. Altogether, with $\Lambda_t:=2|F'(0)|+L+\frac{C_F^2}{c_m}g_t$, we obtain, for a.e.\ $s\in[0,T]$,
\begin{align*}
&2\<A(u_s)-A(v_s),u_s-v_s\>+2\big(F(u_s)-F(v_s),u_s-v_s\big)_{-1}\\
&\quad+\|B(u_s)-B(v_s)\|_{L_2(S,H^{-1})}^2\\
&\le \Lambda_s\|u_s-v_s\|_{-1}^2-c_m\int_U\big(|u_s|^{m-1}+|v_s|^{m-1}\big)(u_s-v_s)^2\,dx\\*
&\le \Lambda_s\|u_s-v_s\|_{-1}^2.
\end{align*}

\emph{Step 3: conclusion.} The process $t\mapsto\exp(-\int_0^t\Lambda_s\,ds)$ is continuous, adapted and positive. By It\^o's product rule and Step 2,
\begin{align*}
&\exp\Big(-\int_0^t\Lambda_s\,ds\Big)\|u_t-v_t\|_{-1}^2\\
&=\int_0^t\exp\Big(-\int_0^s\Lambda_r\,dr\Big)\Big(2\<A(u_s)-A(v_s),u_s-v_s\>\\
&\qquad+2\big(F(u_s)-F(v_s),u_s-v_s\big)_{-1}+\|B(u_s)-B(v_s)\|_{L_2(S,H^{-1})}^2\\
&\qquad-\Lambda_s\|u_s-v_s\|_{-1}^2\Big)\,ds+\int_0^t\exp\Big(-\int_0^s\Lambda_r\,dr\Big)\,dN_s\\
&\le\int_0^t\exp\Big(-\int_0^s\Lambda_r\,dr\Big)\,dN_s=:\tilde N_t.
\end{align*}
Thus $\tilde N$ is a nonnegative continuous local martingale with $\tilde N_0=0$. By Fatou's lemma, $\tilde N$ is a supermartingale, so that $\tilde\E\tilde N_t\le0$, and hence $\tilde N_t=0$, $\tilde\P$-a.s., for every $t\in[0,T]$. Consequently, $u_t=v_t$, $\tilde\P$-a.s., for every $t\in[0,T]$, and, by the continuity of $u$ and $v$ in $H^{-1}(U)$, $\tilde\P$-a.s.\ for all $t\in[0,T]$.
\end{proof}

\begin{remark}\label{rem:m-large}
By Assumption~\ref{ass:f-uniqueness}, $|F(r)-F'(0)r|$ is bounded by a constant times $|r|^{\frac{m+1}{2}}$ as $r\to0$; for $F(u)=\gamma(u-u^3)$ with $\gamma>0$, this means that $m\le5$. Without this bound, for instance for $F(u)=\gamma(u-u^3)$ and $m>5$, the Cauchy-Schwarz inequality in Step 2 of the proof of Proposition~\ref{prop:uniqueness} would require the weight
\[\frac{\big(F(u)-F(v)-F'(0)(u-v)\big)^2}{\big(|u|^{m-1}+|v|^{m-1}\big)(u-v)^2},\]
which is unbounded near $\{u=v=0\}$, where the porous medium operator degenerates, so that $F(u)-F'(0)u$ cannot be absorbed into the porous medium dissipation in this way. Pathwise uniqueness in this case seems to require a different approach, for instance $L^1$-methods based on an entropy or a kinetic formulation; see \cite{DGG:19} for stochastic porous media equations, and the remark on reaction terms in \cite[Section 1]{GH:18}, which concerns the torus and is stated there without proof.
\end{remark}

We show that the solutions that arise as limits of the approximating equations satisfy \eqref{eq:integrability}.

\begin{lemma}[Additional integrability]\label{lem:integrability}
Let Assumptions~\ref{ass:noise-L2}, \ref{ass:noise-L6} and~\ref{ass:f-uniqueness} hold and, if $d\ge5$, assume that \eqref{eq:growth} holds. Let $u_0\in L^p(\Omega;L^p(U))$ be $\Fcal_0$-measurable. Let $(\eps_n,\delta_n,\lambda_n)_{n\in\N}\subset(0,1]^3$ with $(\eps_n,\delta_n,\lambda_n)\to0$, and let $\hat u^n$, $n\in\N$, and $\hat u$ be random variables with values in the space $\Zcal$ of Proposition~\ref{prop:limit}, defined on a probability space $(\hat\Omega,\hat\Fcal,\hat\P)$, such that $\hat u^n$ has the same law as $u^{\eps_n,\delta_n,\lambda_n}$ and $\hat u^n\to\hat u$ in $\Zcal$, $\hat\P$-a.s. Then $\hat u$ satisfies \eqref{eq:integrability}, $\hat\P$-a.s.
\end{lemma}

\begin{proof}
Let $\mu:=\frac{m+p-1}{2}$ and $\hat\zeta^n:=j_{\delta_n}(J_{\eps_n,\delta_n}(\hat u^n))$. As $\hat u^n$ has the same law as $u^{\eps_n,\delta_n,\lambda_n}$, Lemma~\ref{lem:Lq} and the Poincar\'e inequality show that the sequence $(\hat\zeta^n)^{[\mu]}$ is bounded in $L^2(\hat\Omega\times(0,T);H^1_0(U))$, and Lemma~\ref{lem:fractional} yields $\hat u^n-\hat\zeta^n\to0$ in $L^2(\hat\Omega\times(0,T)\times U)$. Since $\hat u^n\to\hat u$ in $L^2((0,T)\times U)$, $\hat\P$-a.s., we may pass to a subsequence such that $\hat\zeta^n\to\hat u$ a.e.\ in $\hat\Omega\times(0,T)\times U$ and such that $(\hat\zeta^n)^{[\mu]}$ converges weakly in $L^2(\hat\Omega\times(0,T);H^1_0(U))$. As $(\hat\zeta^n)^{[\mu]}\to\hat u^{[\mu]}$ a.e., the weak limit is $\hat u^{[\mu]}$. In particular, $\hat u^{[\mu]}\in L^2(0,T;H^1_0(U))$, $\hat\P$-a.s., and the Sobolev embedding $H^1_0(U)\hookrightarrow L^{\frac{2(3\vee d)}{(3\vee d)-2}}(U)$ yields
\[\int_0^T\Big(\int_U|\hat u_t|^{\frac{3\vee d}{(3\vee d)-2}(m+p-1)}\,dx\Big)^{\frac{(3\vee d)-2}{3\vee d}}\,dt<\infty,\quad\hat\P\text{-a.s.}\]
Since $2\ell\le p$, we have $2\ell-m-1\le m+p-1$. Moreover,
\[\frac{3\vee d}{2}(2\ell-m-1)\le\frac{3\vee d}{(3\vee d)-2}(m+p-1).\]
Indeed, for $d\ge5$, this is equivalent to \eqref{eq:growth}, and for $d\le4$, it follows from the preceding inequality, as $(3\vee d)-2\le2$. As $U$ and $(0,T)$ are bounded, \eqref{eq:integrability} follows from H\"older's inequality.
\end{proof}

\begin{corollary}[Strong solutions]\label{cor:strong}
Let the assumptions of Theorem~\ref{thm:main} (ii) hold, let $T>0$, and let $(\eps_n,\delta_n,\lambda_n)_{n\in\N}\subset(0,1]^3$ with $(\eps_n,\delta_n,\lambda_n)\to0$. Then $u^n:=u^{\eps_n,\delta_n,\lambda_n}$ converges in probability in the space $\Zcal$ of Proposition~\ref{prop:limit} to an $\{\Fcal_t\}$-adapted process $u$, and $(\Omega,\Fcal,\{\Fcal_t\},\P,W,u)$ is a martingale solution to \eqref{eq:main} on $[0,T]$ with $u(0)=u_0$, $\P$-a.s. Moreover, $u$ satisfies \eqref{eq:integrability}. In particular, \eqref{eq:main} has a unique probabilistically strong solution in the class given by \eqref{eq:integrability}.
\end{corollary}

\begin{proof}
We use the criterion of Gy\"ongy and Krylov, see \cite[Lemma 1.1]{GK:96}: a sequence of random variables $X_n$ with values in a Polish space $E$ converges in probability if and only if for every pair of subsequences $(X_{l_k})$ and $(X_{n_k})$, there exists a further subsequence along which the joint laws of $(X_{l_k},X_{n_k})$ converge weakly to a probability measure supported on the diagonal $\{(x,y)\in E\times E:x=y\}$.

Let $(u^{l_k})$ and $(u^{n_k})$ be subsequences. By Proposition~\ref{prop:tightness} and Step 1 of the proof of Proposition~\ref{prop:limit}, the joint laws of $(u^{l_k},u^{n_k},W,(\zeta^{l_k})^{[\kappa]},(\zeta^{n_k})^{[\kappa]})$, where $\kappa=\frac{m+1}{2}$, are tight on $\Zcal\times\Zcal\times C([0,T];S_1)\times L^2_w(0,T;H^1_0(U))^2$. Arguing as in the proof of Proposition~\ref{prop:limit}, we obtain a complete probability space $(\hat\Omega,\hat\Fcal,\hat\P)$, a further subsequence, random variables $(\hat u^{1,k},\hat u^{2,k},\hat W^k)$ with the same laws as $(u^{l_k},u^{n_k},W)$, converging $\hat\P$-a.s.\ to $(\hat u^1,\hat u^2,\hat W)$ in $\Zcal\times\Zcal\times C([0,T];S_1)$, such that $(\hat\Omega,\hat\Fcal,\{\hat\Fcal_t\},\allowbreak\hat\P,\hat W,\hat u^i)$, $i=1,2$, are martingale solutions to \eqref{eq:main}, where $\{\hat\Fcal_t\}$ is the smallest filtration satisfying the usual conditions such that $\hat u^1$, $\hat u^2$ and $\hat W$ are adapted. Here, Steps 2--5 of the proof of Proposition~\ref{prop:limit} are carried out with the smallest filtrations satisfying the usual conditions such that $(\hat u^{1,k},\hat u^{2,k},\hat W^k)$ and $(\hat u^1,\hat u^2,\hat W)$, respectively, are adapted; $\hat W^k$ and $\hat W$ are cylindrical Wiener processes with respect to these filtrations by the arguments of Steps 2 and 4, since $u^{l_k}$ and $u^{n_k}$ are both $\{\Fcal_t\}$-adapted. Since $u^{l_k}_0=u^{n_k}_0=u_0$, the laws of $(\hat u^{1,k}_0,\hat u^{2,k}_0)$ are supported on the diagonal of $H^{-1}(U)\times H^{-1}(U)$, which is closed, so that $\hat u^1_0=\hat u^2_0$, $\hat\P$-a.s. By Lemma~\ref{lem:integrability}, $\hat u^1$ and $\hat u^2$ satisfy \eqref{eq:integrability}. By Proposition~\ref{prop:uniqueness}, $\hat u^1=\hat u^2$, $\hat\P$-a.s. Hence the joint laws of $(u^{l_k},u^{n_k})$ converge weakly to the law of $(\hat u^1,\hat u^1)$, which is supported on the diagonal of $\Zcal\times\Zcal$. By the criterion above, $u^n$ converges in probability in $\Zcal$ to some random variable $u$.

Passing to a subsequence, $u^n\to u$ in $\Zcal$, $\P$-a.s. In particular, $u$ is $\{\Fcal_t\}$-adapted, as the filtration is complete. Repeating Steps 3 (i)--(iv) and 5 of the proof of Proposition~\ref{prop:limit} on the original probability space, with $\tilde u^n$, $\tilde W^n$ and $\tilde W$ replaced by $u^n$, $W$ and $W$, where the measurability of $B(u)$ follows as in Step 4, shows that $(\Omega,\Fcal,\{\Fcal_t\},\P,W,u)$ is a martingale solution to \eqref{eq:main} with $u(0)=\lim_nu^n(0)=u_0$. Moreover, $u$ satisfies \eqref{eq:integrability} by Lemma~\ref{lem:integrability}. Uniqueness follows from Proposition~\ref{prop:uniqueness}.
\end{proof}

In the situation of Corollary~\ref{cor:strong}, let $\zeta^n:=j_{\delta_n}(J_{\eps_n,\delta_n}(u^n))$. If $m+1<p$, then $\zeta^n$ also converges to $u$ in probability in $L^{m+1}((0,T)\times U)$. Indeed, by Lemma~\ref{lem:fractional}, $u^n-\zeta^n\to0$ in $L^2(\Omega\times(0,T)\times U)$, and by Lemma~\ref{lem:approx-operators} (i) and (iii), applied with the functions $\psi_N$ from the proof of Lemma~\ref{lem:Lq}, and letting $N\to\infty$, we have $\|\zeta^n_t\|_{L^p}\le\|u^n_t\|_{L^p}$, so that the sequence $\zeta^n$ is bounded in $L^p(\Omega\times(0,T)\times U)$ by Lemma~\ref{lem:Lq}. As $2<m+1<p$, the claim follows by interpolation.

\begin{proof}[Proof of Theorem~\ref{thm:main} (ii)]
This follows from Proposition~\ref{prop:uniqueness} and Corollary~\ref{cor:strong}.
\end{proof}

\appendix

\section{Some useful inequalities}\label{app:A}

Throughout this appendix, $U\subset\R^d$ is a bounded domain with Lipschitz boundary. Recall that $z^{[r]}=|z|^{r-1}z$ for $r>0$ and $z\in\R$, so that $(z^{[r]})^{[1/r]}=z$.

\begin{lemma}\label{lem:porous-medium-inequality}
Let $\kappa>1$ and $x,y\in\R$. Then
\begin{equation}\label{eq:weighted-monotonicity}
(x^{[\kappa]}-y^{[\kappa]})(x-y)\ge \kappa2^{-\kappa-2}\big(|x|^{\kappa-1}+|y|^{\kappa-1}\big)|x-y|^2.
\end{equation}
\end{lemma}

\begin{proof}
We may assume that $|y|\le|x|$. We have
\[x^{[\kappa]}-y^{[\kappa]}=\kappa(x-y)\int_0^1|y+\theta(x-y)|^{\kappa-1}\,d\theta,\]
and, for $\theta\in[\frac34,1]$, $|y+\theta(x-y)|=|\theta x+(1-\theta)y|\ge\theta|x|-(1-\theta)|y|\ge(2\theta-1)|x|\ge\frac12|x|$. Hence
\[(x^{[\kappa]}-y^{[\kappa]})(x-y)\ge\frac\kappa4\Big(\frac{|x|}{2}\Big)^{\kappa-1}|x-y|^2=\kappa2^{-\kappa-1}|x|^{\kappa-1}|x-y|^2,\]
and \eqref{eq:weighted-monotonicity} follows from $|y|^{\kappa-1}\le|x|^{\kappa-1}$.
\end{proof}

For $s\in(0,1)$ and $p\in[1,\infty)$, we denote by $W^{s,p}(U)$ the fractional Sobolev (Sobolev--Slobodeckij) space of all $v\in L^p(U)$ such that
\[
[v]_{s,p}:=\left(\int_U\int_U\frac{|v(x)-v(y)|^p}{|x-y|^{d+sp}}\,dx\,dy\right)^{1/p}<\infty,
\]
equipped with the norm $\|v\|_{W^{s,p}}:=\big(\|v\|_{L^p}^p+[v]_{s,p}^p\big)^{1/p}$, see \cite{DNPV:12}. We use the following two facts, see \cite[Proposition 2.2 and Theorem 7.1]{DNPV:12}, and recall that bounded Lipschitz domains are extension domains for $W^{s,p}$ by \cite[Theorem 5.4]{DNPV:12}.
\begin{enumerate}[(i)]
\item For every $s\in(0,1)$ and $p\in[1,\infty)$, there exists $C=C(s,p,U)>0$ such that $\|v\|_{W^{s,p}}\le C\|v\|_{W^{1,p}}$ for all $v\in W^{1,p}(U)$.
\item For every $s\in(0,1)$ and $p\in[1,\infty)$, the embedding $W^{s,p}(U)\hookrightarrow L^p(U)$ is compact.
\end{enumerate}
For $p\neq 2$, the space $W^{s,p}(U)$ coincides with the Besov space $B^s_{p,p}(U)$ and not with the Bessel potential space $H^s_p(U)=F^s_{p,2}(U)$. However, $H^{s+\eps}_p(U)\hookrightarrow W^{s,p}(U)\hookrightarrow H^{s-\eps}_p(U)$ for every $\eps>0$, see \cite{triebel}, so that the results below remain valid with $H^\theta_{2\kappa}$ in place of $W^{\theta,2\kappa}$, as $\theta$ ranges over an open interval.

Next, we shall record a variant of the Stroock-Varopoulos inequality together with its proof. See e.g.\ \cite[Lemma 3.6]{DGG2020} for another version of this result.
The inequality originates from \cite{V:85,stroock}, see also \cite{CG:03}. Proposition~\ref{runst1} and Corollary~\ref{stroock} below are variants of results in \cite{HT:24}; for the reader's convenience, we give a self-contained proof.

\begin{proposition}\label{runst1}
Let $\kappa>1$ and $\theta\in(0,\frac{1}{\kappa})$. There exists a constant $C=C(\kappa,\theta,U)>0$ such that for every $T>0$ and every measurable $\eta\colon(0,T)\times U\to\R$ with $\eta^{[\kappa]}\in L^2(0,T;W^{1,2}(U))$, we have $\eta\in L^{2\kappa}(0,T;W^{\theta,2\kappa}(U))$ and
\begin{equation}\label{eq:SV-fractional}
\int_0^T\|\eta(s)\|_{W^{\theta,2\kappa}}^{2\kappa}\,ds\le C\left(\int_0^T\big\|\nabla\big(\eta(s)^{[\kappa]}\big)\big\|_{L^2}^2\,ds+\int_0^T\|\eta(s)\|_{L^2}^{2\kappa}\,ds\right).
\end{equation}
\end{proposition}

\begin{proof}
\emph{Step 1: the fractional seminorm.} We show that for every $g\in W^{1,2}(U)$, the function $v:=g^{[1/\kappa]}$ satisfies
\begin{equation}\label{eq:SV-step1}
\|v\|_{W^{\theta,2\kappa}}^{2\kappa}\le C\left(\|\nabla g\|_{L^2}^2+\|g\|_{L^2}^2\right),
\end{equation}
with $C=C(\kappa,\theta,U)$. For $\mu\in(0,1]$ and $r,t\in\R$, we have
\begin{equation}\label{eq:hoelder-power}
|r^{[\mu]}-t^{[\mu]}|\le 2^{1-\mu}|r-t|^\mu.
\end{equation}
Indeed, if $0\le t\le r$, then $r^\mu-t^\mu\le(r-t)^\mu$ by the subadditivity of $z\mapsto z^\mu$ on $[0,\infty)$; if $t<0<r$, then $r^\mu+|t|^\mu\le 2^{1-\mu}(r+|t|)^\mu=2^{1-\mu}|r-t|^\mu$ by the concavity of $z\mapsto z^\mu$. The remaining cases follow by symmetry, since $z\mapsto z^{[\mu]}$ is odd.

Set $\sigma:=\kappa\theta\in(0,1)$. By \eqref{eq:hoelder-power} with $\mu=1/\kappa$, we have $|v(x)-v(y)|^{2\kappa}\le 2^{2\kappa-2}|g(x)-g(y)|^2$ for all $x,y\in U$, and hence
\begin{align*}
[v]_{\theta,2\kappa}^{2\kappa}&=\int_U\int_U\frac{|v(x)-v(y)|^{2\kappa}}{|x-y|^{d+2\kappa\theta}}\,dx\,dy\\
&\le 2^{2\kappa-2}\int_U\int_U\frac{|g(x)-g(y)|^{2}}{|x-y|^{d+2\sigma}}\,dx\,dy=2^{2\kappa-2}[g]_{\sigma,2}^2.
\end{align*}
Since, moreover, $\|v\|_{L^{2\kappa}}^{2\kappa}=\|g\|_{L^2}^2$, fact (i) yields
\[
\|v\|_{W^{\theta,2\kappa}}^{2\kappa}\le\|g\|_{L^2}^2+2^{2\kappa-2}[g]_{\sigma,2}^2\le C\|g\|_{W^{1,2}}^2,
\]
which is \eqref{eq:SV-step1}.

\emph{Step 2: the lower-order term.} We show that for every $g\in W^{1,2}(U)$ and $v:=g^{[1/\kappa]}$,
\begin{equation}\label{eq:SV-step2}
\|g\|_{L^2}\le C\left(\|\nabla g\|_{L^2}+\|v\|_{L^2}^\kappa\right),
\end{equation}
with $C=C(\kappa,U)$. Let $r:=2/\kappa\in(0,2)$ and $\|h\|_r:=\left(\int_U|h|^r\,dx\right)^{1/r}$, so that $\|g\|_r=\|v\|_{L^2}^\kappa$. For $h_1,h_2\in L^2(U)$, we have $\|h_1+h_2\|_r\le c_r(\|h_1\|_r+\|h_2\|_r)$ with $c_r:=1\vee2^{1/r-1}$, and $\|h_1\|_r\le|U|^{1/r-1/2}\|h_1\|_{L^2}$ by H\"older's inequality. Let $\bar g:=|U|^{-1}\int_U g\,dx$. Since $U$ is connected with Lipschitz boundary, the Poincar\'e-Wirtinger inequality $\|g-\bar g\|_{L^2}\le C_P\|\nabla g\|_{L^2}$ holds. Therefore,
\[
|U|^{1/r}|\bar g|=\|\bar g\|_r\le c_r\left(\|g\|_r+\|g-\bar g\|_r\right)\le c_r\|g\|_r+c_r|U|^{1/r-1/2}C_P\|\nabla g\|_{L^2},
\]
and consequently,
\[
\|g\|_{L^2}\le\|g-\bar g\|_{L^2}+|U|^{1/2}|\bar g|\le(1+c_r)C_P\|\nabla g\|_{L^2}+c_r|U|^{1/2-1/r}\|v\|_{L^2}^\kappa,
\]
which is \eqref{eq:SV-step2}.

\emph{Step 3: conclusion.} Combining \eqref{eq:SV-step1} and \eqref{eq:SV-step2}, we obtain for every $g\in W^{1,2}(U)$ and $v:=g^{[1/\kappa]}$ that
\begin{equation}\label{eq:SV-pointwise}
\|v\|_{W^{\theta,2\kappa}}^{2\kappa}\le C\left(\|\nabla g\|_{L^2}^2+\|v\|_{L^2}^{2\kappa}\right),
\end{equation}
with $C=C(\kappa,\theta,U)$. Next, we show that $g\mapsto g^{[1/\kappa]}$ is continuous from $W^{1,2}(U)$ to $W^{\theta,2\kappa}(U)$. Let $g_n\to g$ in $W^{1,2}(U)$ and set $v_n:=g_n^{[1/\kappa]}$, $v:=g^{[1/\kappa]}$. By \eqref{eq:hoelder-power}, $\|v_n-v\|_{L^{2\kappa}}^{2\kappa}\le 2^{2\kappa-2}\|g_n-g\|_{L^2}^2\to0$. Furthermore, the integrand of $[v_n-v]_{\theta,2\kappa}^{2\kappa}$ is bounded by
\[
2^{4\kappa-3}\,\frac{|g_n(x)-g_n(y)|^2+|g(x)-g(y)|^2}{|x-y|^{d+2\sigma}},
\]
which converges in $L^1(U\times U)$, since $[g_n-g]_{\sigma,2}\to0$ by fact (i). Along a subsequence with $g_n\to g$ a.e.\ in $U$, the integrand converges to zero a.e.\ in $U\times U$, so that $[v_n-v]_{\theta,2\kappa}\to0$ by the generalized dominated convergence theorem. As the limit does not depend on the subsequence, the whole sequence converges.

Since $\eta(s)=(\eta(s)^{[\kappa]})^{[1/\kappa]}$ and $\eta^{[\kappa]}$ is strongly measurable with values in $W^{1,2}(U)$, the continuity just shown implies that $\eta$ is strongly measurable with values in $W^{\theta,2\kappa}(U)$. Applying \eqref{eq:SV-pointwise} with $g:=\eta(s)^{[\kappa]}$, so that $v=\eta(s)$, for a.e.\ $s\in(0,T)$, and integrating over $s\in(0,T)$, we obtain \eqref{eq:SV-fractional}, and in particular $\eta\in L^{2\kappa}(0,T;W^{\theta,2\kappa}(U))$.
\end{proof}

\begin{corollary}\label{stroock}
Let $\kappa>1$ and $\theta\in(0,\frac{1}{\kappa})$. Then there exists $C=C(\kappa,\theta,U)>0$ such that for every $T>0$ and every $\eta$ as in Proposition~\ref{runst1}, the function $\eta$ belongs to $L^{2\kappa}(0,T;W^{\theta,2}(U))$ and satisfies
\[
\int_0^T\|\eta(s)\|_{W^{\theta,2}}^{2\kappa}\,ds\le C\left(\int_0^T\big\|\nabla\big(\eta(s)^{[\kappa]}\big)\big\|_{L^2}^2\,ds+\int_0^T\|\eta(s)\|_{L^2}^{2\kappa}\,ds\right).
\]
\end{corollary}

\begin{proof}
Let $\theta':=\frac12(\theta+\frac1\kappa)\in(\theta,\frac1\kappa)$ and $v\in W^{\theta',2\kappa}(U)$. By H\"older's inequality with exponents $\kappa$ and $\frac{\kappa}{\kappa-1}$,
\begin{align*}
[v]_{\theta,2}^2&=\int_U\int_U\frac{|v(x)-v(y)|^2}{|x-y|^{\frac{d+2\kappa\theta'}{\kappa}}}\,|x-y|^{\frac{d+2\kappa\theta'}{\kappa}-d-2\theta}\,dx\,dy\\
&\le[v]_{\theta',2\kappa}^2\left(\int_U\int_U|x-y|^{-d+\frac{2\kappa(\theta'-\theta)}{\kappa-1}}\,dx\,dy\right)^{\frac{\kappa-1}{\kappa}},
\end{align*}
where the last integral is finite, since $U$ is bounded and $\theta'>\theta$. Together with $\|v\|_{L^2}\le|U|^{\frac12-\frac{1}{2\kappa}}\|v\|_{L^{2\kappa}}$, this yields $\|v\|_{W^{\theta,2}}\le C\|v\|_{W^{\theta',2\kappa}}$ with $C=C(\kappa,\theta,U)$. The claim now follows from Proposition~\ref{runst1} with $\theta'$ in place of $\theta$.
\end{proof}

\section*{Declarations}
%\noindent
%\textbf{Acknowledgments.} 

\noindent
\textbf{Funding.}
The research of the author was supported by the European Union's Horizon Europe research and innovation programme under the Marie Sk\l{}odowska-Curie Actions Staff Exchanges (Grant agreement no.~101183168 -- LiBERA, Call: HORIZON-MSCA-2023-SE-01).

\noindent
\textbf{Disclaimer.}
Funded by the European Union. Views and opinions expressed are however those of the author only and do not necessarily reflect those of
the European Union or the European Education and Culture Executive Agency (EACEA). Neither the European Union nor EACEA can be held responsible for them.

\noindent
\textbf{Ethical approval.} Not applicable.

\noindent
\textbf{Competing interests.} Not applicable.

\noindent
\textbf{Authors' contributions.}
Not applicable.

\noindent
\textbf{Availability of data and materials.} Data sharing not applicable to this article as no datasets were generated or analyzed during the current study.

\noindent
\textbf{Use of generative AI.} During the preparation of this manuscript, the author used Claude (Anthropic) to assist with drafting and editing parts of the text and the \LaTeX{} source, and with checking proofs and references. The main ideas of this work are the author's own. The author reviewed and edited all content and takes full responsibility for the content of the publication.

\end{document}